\documentclass[11pt,a4paper]{article}
\usepackage[utf8]{inputenc}
\usepackage{amssymb,amsthm}
\usepackage{amsmath}
\usepackage[]{algorithm}
\usepackage{algpseudocode}
\usepackage{graphicx}
\usepackage{subcaption}
\usepackage[margin=3cm]{geometry}
\usepackage{comment}
\usepackage{url}
\usepackage[normalem]{ulem} 
\usepackage{accents}
\usepackage{enumitem}
\usepackage{tikz-cd}
\usepackage{bbm}
\usepackage{multirow}
\usepackage{array}
\usepackage[thinlines]{easytable}
\usepackage{pgfplots}
\usepackage{cite}
\usepackage[british]{babel}
\usepackage{setspace}
\usepackage{accents}
\usepackage{enumitem}
\usepackage[thinlines]{easytable}
\usepackage{pgfplots}
\usepackage{cancel}

\usepackage{accents}
\usepackage{enumitem}
\usepackage{tikz-cd}
\usepackage{bbm}
\usepackage{multirow}
\usepackage{array}
\usepackage[thinlines]{easytable}

\usepackage{ulem}

\newtheorem{theorem}{Theorem}[section]
\newtheorem{definition}[theorem]{Definition}

\newtheorem{proposition}[theorem]{Proposition}
\newtheorem{corollary}[theorem]{Corollary}

\newcommand{\dto}{\xrightarrow[t\to\infty]{}}

{\begin{proof}[Beweis]}
	{\end{proof}}
\newtheorem{example}[theorem]{Example}

\theoremstyle{remark}
\newtheorem{remark}[theorem]{Remark}

\title{
\textbf{A martingale approach to a last passage problem for spectrally negative additive processes}
}
\author{Aria Ahari$^1$\footnote{ahari.aria@ucy.ac.cy}, Larbi Alili$^2$\footnote{l.alili@warwick.ac.uk}, Massimiliano Tamborrino$^2$\footnote{massimiliano.tamborrino@warwick.ac.uk}}
\date{\small $^1$ Department of Mathematics and Statistics, University of Cyprus, Nicosia, CY-1678, 
Cyprus.\\
$^2$ Department of Statistics, University of Warwick, Coventry, CV4 7AL, United Kingdom.}

\begin{document} 
\maketitle
\begin{abstract}
We are interested in the distribution of the last passage time above a moving boundary for spectrally negative semimartingales with independent increments. We show that this problem is closely linked to the non-negative solutions of their Kolmogorov backward differential equation, outline the conditions under which these solutions become martingales, and provide their representation in terms of last passage times. Using exponential martingales, we construct a family of martingales and establish a strong law of large numbers for these processes, yielding conditions under which they converge to zero. This enables us to give a more simplified representation in terms of last passage times to the boundaries constructed from such martingale functions. Two examples of non-linear boundaries are given. Finally, we consider the class of spectrally negative L\'evy processes, particularly those with phase-type jumps, and give examples of last passage time distribution functions.\\

\end{abstract}

\section{Introduction}
Let $X:=(X_t)_{t \geq 0} $ be a one-dimensional real-valued spectrally negative semimartingale with independent increments (PII for short), see \cite[Definition II.4.1]{jacod2002limit}. Here, we study the probability distribution of the last time that $X_t$ crosses a boundary $g(t)$ for some $t > 0$ for a class of smooth functions. More precisely, we study the distribution of the random time
\[
\sigma^g = \sup \{s>0; \ X_s \geq g(s) \},
\]
which is known as the last passage time (LPT) above $g$, where $g$ is a smooth function. When $X$ is the standard Brownian motion (BM), Robbins and Siegmund \cite{robbins1970boundary, robbins1973statistical} gave a thorough investigation of such random times, although they did not use the terminology of last passage times, and showed that this problem is intrinsically connected with space-time martingales and their asymptotic behaviour. They also applied the same procedure to other stochastic processes such as the Bessel process of dimension three or a one-sided stable process of index $1/2$. Such boundary crossing probabilities are of particular interest as they arise in certain statistical methods, such as power-one tests and confidence sequences \cite{robbins1970statistical, robbins1970boundary, robbins1973statistical, ville1939etude, wald1947sequential}, as well as several applications in finance, such as the last time the price of a risky asset is above a level, models default risk and pricing of European options \cite{profetayor2010option, NikeghPlatenLPTSurvey}.  
Furthermore, Lai \cite{lai1974martingales} analysed the question of when certain functions are martingale functions, and extended the one-sided $1/2$-stable example to one-sided stable processes with stability parameter $\alpha \in (0, 1)$. In the context of boundary crossing problems for the BM, Lerche \cite{lerche1986boundary} explained the subtle connection between Siegmund and Robbins's approach, which is referred to as the method of weighted likelihood functions, and the celebrated \textit{method of images} \cite{lerche1986boundary} by using the time inversion property of the Wiener process. Using both approaches in the BM setting, one may obtain explicit results for the distribution of the first passage time (FPT) $T_{0}^f$, where
\[
T_t^{f} = \inf \{ s \geq t;\ X_{s} \geq  f(s)\}, \quad t \geq 0.\]
In this work, we focus on processes with independent increments that jump only downwards. An important class of such processes is that of spectrally negative L\'evy processes. In the FPT setting, the case where $f$ is a constant barrier has been extensively studied under the classical fluctuation theory of L\'evy processes \cite{bertoin1996levy, kyprianou2014fluctuations, sato1999levy}. By contrast, the case of nonlinear boundaries has been investigated much less extensively, despite being of significant interest due to its applications to sequential analysis, option pricing problems in finance, insurance models, see, e.g. \cite{Redner2001Guide,Ariathesis2024} and references therein. For general L\'evy processes, the asymptotic behaviour of the tail of the FPT distribution for boundaries with certain properties has been explored in \cite{Krammsavov2015firstpassage, Kaji2017, novikov1981martingale}. The goal of this work is to derive and characterise the LPT distribution for the class of PII.

 After introducing some notation and recalling key properties of processes with independent increments in Section \ref{notations PII}, we use exponential martingales to construct a family of martingales, which are mixtures of exponential martingales. We then develop smooth boundaries with properties given in Proposition \ref{lemma boundary properties PII}. In Section \ref{section SLLN}, we start by stating a strong law of large numbers (SLLN) for the class of PII in Theorem \ref{thm SLLN for PII}. Then, we present the main result of this paper in Theorem \ref{thm asym PII martingale}, which gives conditions under which these mixtures of exponential martingales converge to 0 almost surely. In Section \ref{section theorem proofs}, we show that when these martingales converge to 0, an elegant expression for probabilities involving LPTs is obtained. We also briefly discuss these results for BMs in Section \ref{section PII BM pre}. We  devote the last section of this paper to spectrally negative L\'evy processes, considering a few examples such as processes with phase-type jumps.
\section{Notations and preliminaries} \label{notations PII}
Let $X:=(X_t)_{t \geq 0} $ be a one-dimensional real-valued spectrally negative process with independent increments and $X_0=0$, which is a semimartingale defined on the filtered probability space $(\Omega, (\mathcal{F}_{t})_{t \geq 0}, \mathcal{F}, \mathbb{P})$, where $(\mathcal{F}_{t})_{t \geq 0}$ is a natural filtration of $X$. This is a  c\`adl\`ag process such that for all $0 \leq s \leq t$, $X_t - X_s$ is independent of $\mathcal{F}_s$. Denote its semimartingale triplet by $(B, C, \nu)$, where each element is necessarily deterministic, see \cite[Theorem II.4.15]{jacod2002limit}, meaning that $B$ and $C$ are functions and $\nu$ is a family of measures. Assume that $B = (B_t)_{t \geq 0}$, $C = (C_t)_{t \geq 0}$ and $\nu$ are absolutely continuous with respect to the Lebesgue measure in t, i.e.
\begin{equation} \label{PII semimartingale characteristics}
    B_t = \int_{0}^{t} b_s ds, \qquad C_t = \int_{0}^{t} c_s ds, \qquad {\nu_t(dx) = \int_{0}^{t} \Pi_s(dx) ds},
\end{equation}
with {continuous functions $b:\mathbb{R}^+ \to \mathbb{R}$, $c:\mathbb{R}^+ \to \mathbb{R}^+$} and the kernel $\Pi = (\Pi_t(A))_{t \geq 0, A \in \mathcal{B}(\mathbb{R}^{-})}$ being a positive measure on $\mathbb{R}^{-}$ satisfying, for all $t>0$, 
\begin{equation} \label{usual levy/jump measure assumption}
    \int_{0}^{t} \int_{- \infty}^{0} (x^2 \wedge 1) \Pi_s(dx) ds< \infty.
\end{equation}
$X$ is referred to as spatially homogeneous Markov \textit{additive process} by Sato \cite{sato1999levy}. For every $t \in \mathbb{R}^+$, the distribution of $X_t$ is infinitely divisible, see Chapter 2.9 and Theorem 10.4 of \cite{sato1999levy}. We refer to \cite[Theorem 9.8]{sato1999levy} for the general properties of characteristic triplets.
By the L\'evy–It\^{o} path decomposition (see e.g., \cite[Theorem 19.2]{sato1999levy}), and the absolutely continuity of the triplet elements in \eqref{PII semimartingale characteristics}, we have the following decomposition of $X$ into drift, continuous part, small jumps and big jumps
\begin{equation} \label{Levy-ito path decomposition PII}
\begin{aligned}
        X_t & = B_t + \int_{0}^{t} \sqrt{c_s} dW_s \\
        & +  \lim\limits_{\epsilon \downarrow 0} \int_{0}^{t} \int_{ (-1, \epsilon] } x \{ N_{X}(dx,ds)  - \Pi_s(dx) ds)  \} +  \int_{0}^{t} \int_{ \mathbb{R}/(-1, 0)} x N_{X}(dx,ds), \quad t \geq 0,
\end{aligned}
\end{equation}
 where $W$ is a standard BM and $N_{X}$ is a Poisson random measure associated with the jumps of $X$. Throughout the paper, we use the notations $ \mathbb{P}_{(x_0, t_0)}$ and $\mathbb{E}_{(x_0,t_0)}$ to  denote the probability law and the expectation with respect to it of the process starting from $x_0$ at time $t_0$, respectively. We set $ \mathbb{P}_{(0, 0)} := \mathbb{P}$ to simplify the notation. As the considered processes only have negative jumps, i.e. $\Pi_t ((0,\infty))=0$, we have
\[
    \mathbb{E}[e^{\theta X_t} ] < \infty \; \; \; \text{for all} \; \; \; \theta>0,
\]
see \cite[Proposition 1]{salminen2018exponential}. Thus, it is more convenient to work with the Laplace exponent 
\[
\mathbb{E}[e^{\theta X_t}] = e^{\psi(t, \theta)},
\]
where $\psi: [0,\infty) \times [0,\infty) \to \mathbb{R}$ has the following form 
\[
\psi(t, \theta) = \theta B_t + \frac{1}{2} \theta^2 C_t + \int_{0}^{t} \int_{-\infty}^{0} \left(e^{\theta x} - 1 - \theta x \mathbbm{1}_{\{x>-1\}} \right) \Pi_s(dx)ds.
\]
Here, $t \mapsto \psi(t, \theta)$ is a continuous function for $\theta$ fixed, with $\psi(t,0) = 0$, while $\theta \mapsto \psi(t, \theta)$ is (infinitely) differentiable for each $t$ fixed, with $\psi(0, \theta)=0$ for all $\theta \geq 0$.
We exclude the degenerate cases when $X$ is either deterministic or decreasing, i.e., for all $t>0$, we exclude the cases with $C_t = 0$ and either $\Pi_t((- \infty, 0))=0$ or $\int_{0}^{t} \int_{- \infty}^{0} (x \wedge 1) \Pi_s(dx) ds< \infty$ with $\delta_t \leq 0$, where
\[
\delta_t = B_t - \int_{0}^{t} \int_{-1}^{0}  x  \Pi_s(dx)ds
\]
is entering into the Laplace exponent as
\[
    \psi(t, \theta) = \theta \delta_t - \int_{0}^{t} \int_{-\infty}^{0} (1 - e^{\theta x})   \Pi_s(dx)ds. 
\]
Then, for each $t>0$,
\[
\frac{\partial^2}{\partial \theta^2} \psi(t,\theta) = C_t + \int_{0}^{t} \int_{-\infty}^{0} x^2 e^{\theta x} \Pi_s(dx)ds > 0,
\]
hence $\theta \mapsto \psi(t, \theta)$ is a strictly convex function and $ \psi(t, \theta)\to + \infty$ as $\theta \to \infty$. These properties imply that if for a fix $t>0$, we can let 
\[
    \Phi(t, q) = \sup \{\lambda \geq 0 ; \psi(t, \lambda) = q\}
\]
to be the right inverse of $\psi(t,\cdot)$, then $\Phi(t,0)$ has at most two values, with one always being 0.
Hence, due to the strict convexity of $\theta \mapsto \psi(t, \theta)$, for each fixed $t>0$, we have
\begin{enumerate}[label=(\alph*)]
 \item \makebox[\linewidth]{\(\begin{aligned}[t]
    \psi'_{\theta}(t,0) \geq 0 \; \; \; \Leftrightarrow \; \; \; \psi(t,\theta) > 0, \; \; \forall \theta>0,
        \end{aligned}\)} 
 \item \makebox[\linewidth]{\(\begin{aligned}[t]
    \psi'_{\theta}(t,0)  < 0 \; \; \; \Leftrightarrow \begin{cases}
 \psi(t,\theta) \leq 0 \; \; & \text{for} \; \theta \in [0, \Phi(t,0)],\; \; \\   
 \psi(t,\theta) > 0  & \text{for}\; \; \;  \theta > \Phi(t,0),
\end{cases}
        \end{aligned}\)} 
\end{enumerate}
where 
\begin{equation}
    \label{eq derivatie psi at 0}
    \psi'_{\theta}(t,0)
    :=\partial_\theta\psi(t,0+) = \lim_{\theta\downarrow0}\frac{\psi(t,\theta)}{\theta}
    =B_t+\int_0^t\int_{(-\infty,-1]}
    x\,\Pi_s(dx)\,ds
    \in[-\infty,+\infty).
\end{equation}
Properties (a) and (b) of the Laplace exponent can be interpreted as properties of the process in the L\'evy framework, as mentioned after equation \eqref{equation levy laplace inverse Phi(q)}. Due to the independence of the increments of $X$, 
\[
     \mathbb{E}[e^{\theta (X_t - X_s)}  \; | \; \mathcal{F}_s] = e^{\psi(t,\theta) - \psi(s,\theta)}, \qquad \qquad t>s>0.
\]
Then, the process defined by 
\begin{equation} \label{exponential martingale general PII}
     \mathcal{E}^{\theta}_{t}(X_t) := e^{\theta X_t - \psi(t,\theta)} 
\end{equation}
for $\theta>0$, is a $\mathbbm{P}$-martingale with respect to $(\mathcal{F}_t)_{t \geq 0}$. This process is called \textit{exponential martingale}. Since it is a martingale with unit mean, one can perform a change of measure via
\begin{equation} \label{esscher transfrom PII}
        d \mathbbm{P}^{\theta}_{(x_0,t_0)} |_{\mathcal{F}_t} =  \frac{\mathcal{E}^{\theta}_{t}(X_t)}{\mathcal{E}^{\theta}_{t_0}( x_0)} d \mathbbm{P}_{(x_0,t_0)} |_{\mathcal{F}_t},
\end{equation}
where $t > t_0$ and $x_0 \in \mathbb{R}$. The change of measure above is known as the \textit{Esscher transform}, see e.g. Chapter III.7b of \cite{jacod2002limit}. Under this change of measure, we get another semimartingale with independent increments that has negative jumps, see \cite[Theorem III.7.23]{jacod2002limit}, with Laplace exponent given by $\psi^{c}(t, \theta) = \psi(t, \theta+c) - \psi(t,c)$ for $\theta > -c$, for every $t>0$, when $x_0 = t_0=0$. From the Markov theory point of view, one can study these processes through a time-dependent family of infinitesimal generators of L\'evy-Khintchine form, acting on the space of twice continuously differentiable functions with compact support, given by
\begin{equation} \label{infinitesimal operator of PII}
        \mathcal{L}_{t}f(x)=  b_t f'(x) + \frac{1}{2} c_t f''(x)  +  \int_{- \infty}^{0} (f(x+y) - f(x) - f'(x)y \mathbbm{1}_{\{y>-1\}}) \Pi_t(dy),
\end{equation}
for every $t>0$, see \cite{kolokoltsov2011stochastic, kolokoltsov2011levy}.

Now, according to \eqref{Levy-ito path decomposition PII}, we define the following set of deterministic functions 
\[
\Lambda = \left\{ (C_t)_{t\geq 0}, (\tilde{M}_t)_{t\geq 0}, (L_t)_{t\geq 0}\right\},
\]
where, for $t>0$, we have 
\begin{eqnarray*}
\tilde{M}_t & = & \left \langle \int_{0}^{\cdot} \int_{ (-1, 0] } x \{ N_{X}(dx,ds)  - \Pi_s(dx) ds)  \} \right \rangle_t  = \int_{0}^{t} \int_{- 1}^{0} x^2  \Pi_s(dx) ds,\\
L_t &=&   \mathbb{E} \left( \int_{0}^{t} \int_{ \mathbb{R}/(-1, 0)} N_{X}(dx,ds) \right) = \int_{0}^{t} \int_{- \infty}^{-1}  \Pi_s(dx) ds,
\end{eqnarray*}
where $\langle \cdot \rangle$ represents the angle bracket of the process. Notice that $\tilde{M}$ and $L$ are well-defined by assumption \eqref{usual levy/jump measure assumption}. For our limiting results, we will need the leading term of the $\Lambda$ set, i.e., the function that grows the fastest within $\Lambda$, bearing in mind that one or more elements of $\Lambda$ may be zero.

\begin{definition}[Leading term of $\Lambda$]
A function $A\in\Lambda$ is a leading term of $\Lambda$ if
$A_t>0$ for all sufficiently large $t$ and, for every
$D\in\Lambda$, $\lim\limits_{t \to \infty} D_t/A_t $ exists and is finite. We say that $A$ is a divergent leading
term if, in addition, $A_\infty:=\lim\limits_{t\to\infty}A_t=+\infty$.
 \end{definition}
\begin{remark}A leading term need not exist for arbitrary characteristics,
since the ratios between the members of $\Lambda$ may
oscillate. Moreover, a leading term, when it exists, is not
necessarily unique. In fact, if $A$ and $\widetilde A$ are
two leading terms of $\Lambda$, then  $\lim\limits_{t \to \infty}{A_t}/{\widetilde A_t}  \in(0,\infty)$.
For example, in the case of L\'evy processes, every nonzero
member of $\Lambda$ is a positive constant multiple of $t$
and can therefore be chosen as a leading term.
\end{remark}
\begin{definition}[Admissible normaliser]\label{def:admissible}
A deterministic function \(h:[0,\infty)\to[0,\infty)\) is an
\emph{admissible normaliser} for \(\psi\) if \(h(t)\to+\infty\) and
there exists a finite function \(g:[0,\infty)\to \mathbb{R}\), not identically
zero, such that
\[
 \frac{\psi(t,\theta)}{h(t)}\dto g(\theta)
 \qquad\text{for every }\theta\ge0.
\]
\end{definition}
\section{Asymptotic behaviour of mixture of exponential martingales} \label{section SLLN}
As mentioned in the introduction, an important class of martingales for PII are the exponential martingales $\mathcal{E}_{t}^{\theta}(X_t)$ defined in \eqref{exponential martingale general PII}. We will use these martingales to construct a larger class of martingales, similarly to the technique proposed by Robbins and Siegmund \cite{robbins1970boundary} for the exponential martingale in the BM case. Let $F$ denote a positive $\sigma-$finite measure on $(0,\infty)$, and define the following function 
\begin{equation} \label{f martingale function PII}
    f(x,t) : = \int_{0}^{\infty} \mathcal{E}^{\theta}_{t}(x) F(d \theta).
\end{equation}
We call $f(X_t,t)$ a \textit{mixture of exponential martingales}. We then have the following proposition.

\begin{proposition}
    Assume that $B_t \geq 0$ for all $t>0$, and fix $t_0>0$. Then $f(x,t_0)< \infty$, for all $x \in \mathbb{R}$, implies that $f(x,t) < \infty$ for all $t>t_0$ and $x \in \mathbb{R}$. 
\end{proposition}
\begin{proof}
    {The finiteness of $f(x,t)$ for all $t > t_0$ follows naturally from the structure of $\psi$. Indeed, if $X$ is of type (a), then, by the assumption, the Laplace exponent is non-decreasing in $t$ and a non-negative function, so $f(x,t)< \infty$ for all $x \in \mathbb{R}$ and $t > t_0$. If $X$ is of type (b), then for $x \in \mathbb{R}$ and  $t > t_0$,
\[
 \int_{0}^{\infty} e^{x \theta - \psi(t,\theta)}  F(d \theta)=  \int_{0}^{\Phi(t,0)} e^{x \theta - \psi(t, \theta)}  F(d \theta) +  \int_{\Phi(t,0)}^{\infty} e^{x \theta - \psi(t,\theta)}  F(d \theta),
\]
 with the second integral on the rhs being finite due to the non-negativity of the Laplace exponent. Now, for the first integral, we have
\[
 \int_{0}^{\Phi(t,0)} e^{x \theta - \psi(t,\theta)} F(d \theta) \leq \max\limits_{\theta \in (0, \Phi(t,0)]}  e^{x \theta - \psi(t,\theta)} F([0, \Phi(t,0)]) < \infty,
\]
where the finiteness follows by the fact that the measure $F_{(x_0, t_0)}$ is $\sigma-$finite and the exponential function is bounded for all $\theta \in (0, \Phi(t,0)]$.} 
\end{proof}
By Fubini-Tonelli's theorem, $f(X_t,t)$ has the martingale property with respect to the natural filtration, except that $\mathbb{E}[f(X_t,t)]$ might be infinite. In order to get around this  and obtain a true martingale, we assume that $F$ has finite exponential moments, i.e., 
\begin{equation} \label{condition finite exponential moments}
    \int_{0}^{\infty} e^{\theta x} F (d \theta)  < \infty, \quad    x \in \mathbb{R}.
\end{equation}
This condition \eqref{condition finite exponential moments} is necessary and sufficient for
\begin{equation}\label{neweq}
f(x,t)<\infty, \quad    t\geq 0, \; x \in \mathbb{R}.
\end{equation}
We also define 
\begin{equation} \label{eq definition theta star}
    \theta^* := \inf \{\theta 
    \geq 0; \; F(0, \theta] >0 \} = \inf\operatorname{supp}(F) \geq0,
\end{equation}
where $\textrm{supp}(F)$ denotes the support of $F$. The following theorem gives a SLLN for PII under mild conditions. This result, which might be of interest on its own right, is crucial for the proof of Theorem \ref{thm asym PII martingale} later.
\begin{theorem}[SLLN for PII] \label{thm SLLN for PII}
Let $(X_t)_{t \geq 0}$ be a PII with characteristic triplet $(B,C, \nu)$. Suppose $A$ is a leading term of $\Lambda$ and $A_\infty := \lim\limits_{t \to \infty} A_t =  +\infty$.

\begin{enumerate}[label=(\roman*)]
\item If $L_\infty = +\infty$,
\begin{equation} \label{assumption finite moment big jumps}
  \int_{0}^{t} \int_{- \infty}^{-1} |x| \Pi_s(dx) ds< \infty, \quad t>0,
\end{equation} 
\begin{equation} \label{condition for intensity measure against the big jumps}
    \int_{0}^{\infty} \int_{- \infty}^{-1} \frac{x^2}{(1+L_s)^2} \mathbbm{1}_{ \{|x| \leq 1+ L_s \}}   \Pi_s(dx) ds +  \int_{0}^{\infty} \int_{- \infty}^{-1} \mathbbm{1}_{ \{|x| > 1+ L_s \}}   \Pi_s(dx) ds < \infty,
\end{equation}
and
\begin{equation} \label{condition for expectation of big jumps over A_t heading to 0}
 \lim\limits_{t \to \infty} \frac{1}{L_t}\int_{0}^{t}  \int_{- \infty}^{-1} x  \mathbbm{1}_{ \{|x| > 1+ L_s \}} \Pi_s(dx) ds = 0, 
\end{equation}
then
\begin{equation} \label{eq SLLN for PII}
     \lim_{t \to \infty}
    \frac{X_t-\psi'_{\theta}(t,0)}{A_t}
    =0,
    \qquad a.s,
\end{equation}
where $ \psi'_{\theta}(t,0)$ is defined in \eqref{eq derivatie psi at 0}. Consequently, whenever
\[
    \lim_{t \to \infty}
    \frac{\psi'_{\theta}(t,0)}{A_t}
    =c
    \in [-\infty,+\infty],
\]
we have
\[
    \lim_{t \to \infty}
    \frac{X_t}{A_t}
    =c,
    \qquad a.s.
\]
\item If $L_\infty < +\infty$, then 
\begin{equation} 
         \lim_{t \to \infty}
   \frac{X_t- B_t}{A_t}
    =0,
    \qquad a.s. 
\end{equation}
Consequently, whenever
\[
    \lim_{t \to \infty}
    \frac{B_t}{A_t}
    =c
    \in [-\infty,+\infty],
\]
we also have
\[
    \lim_{t \to \infty}
    \frac{X_t}{A_t}
    =c,
    \qquad a.s.
\]
\end{enumerate}
\end{theorem}
\begin{proof}
\begin{enumerate}[label=(\roman*)]

   \item  Using the L\'evy–It\^{o} path decomposition of the process \eqref{Levy-ito path decomposition PII} and condition \eqref{assumption finite moment big jumps}, we have
    \[
    \lim\limits_{t \to \infty}  \frac{X_t - \psi'_{\theta}(t,0)}{A_t} = \lim\limits_{t \to \infty}  \left(  \frac{\bar{C}_t}{A_t} + \frac{M_t}{A_t} + \frac{J_t - \mathbb{E}[J_t]}{A_t}  \right),
    \]
where $\bar{C}_t = \int_{0}^{t} \sqrt{c_s} dW_s $, $M_t =  \int_{0}^{t} \int_{ -1 }^{0} x \{ N_{X}(dx,ds)  - \Pi_s(dx) ds)  \}$, $J_t =  \int_{0}^{t} \int_{- \infty}^{-1} x N_{X}(dx,ds)$ and $\mathbb{E}[J_t] =   \int_{0}^{t} \int_{- \infty}^{-1} x \Pi_s(dx) ds$. Now, both $\bar{C}_t$ and $M_t$ are square-integrable martingales, so by Corollary 1 of \cite[Chapter 2.6]{liptser2012theory}, together with the fact that $A$ is the leading term with $A_\infty = +\infty$, we can write
\begin{equation} \label{SLLN cts small jump 0 limit}
\lim\limits_{t \to \infty} \left( \frac{\bar{C}_t}{A_t} + \frac{M_t}{A_t} \right) = \lim\limits_{t \to \infty} \left( \frac{\bar{C}_t}{\langle \bar{C} \rangle_t}  \frac{\langle \bar{C} \rangle_t}{A_t}+ \frac{M_t}{\langle M \rangle_t}  \frac{\langle M \rangle_t}{A_t} \right) = 0, \quad a.s.
\end{equation}

Notice that the convergence to 0 still holds even if $\langle \bar{C} \rangle_\infty < \infty$ or $\langle M \rangle_\infty < \infty$, due to the fact that this would imply the processes $\bar{C}$ or $M$ would also be finite almost surely  as $t\rightarrow \infty$, see Theorem 5 of \cite[Chapter 2.6]{liptser2012theory}. 
Now, due to the independence of increments property of $J:= (J_t)_{t \geq0}$ and condition \eqref{assumption finite moment big jumps}, $J_t  - \mathbb{E}(J_t)$ is a martingale, and we can decompose $J_t$ into
\[
J_t =  \int_{0}^{t} \int_{- \infty}^{-1} x \mathbbm{1}_{ \{|x| \leq 1+ L_s \}}   N_{X}(dx,ds) +  \int_{0}^{t} \int_{- \infty}^{-1} x \mathbbm{1}_{ \{|x| > 1+ L_s \}}   N_{X}(dx,ds) = J^{(2)}_t + J^{(1)}_t,
\]
where $\left(J_t^{(2)} - \mathbb{E}[J_t^{(2)}] \right)_{t \geq0}$ is a square-integrable martingale due to  \eqref{assumption finite moment big jumps} and the fact that $|\Delta J_t^{(2)}| \leq 1+ L_t$, where $L_t$ is non-decreasing and finite for each $t$.
We want to show
\[
 \lim\limits_{t \to \infty}  \left( \frac{ J_t  - \mathbb{E}(J_t)}{L_t}  \right) =  \lim\limits_{t \to \infty}  \left( \frac{ J_{t}^{(1)}  - \mathbb{E}[J_{t}^{(1)}] + J_{t}^{(2)}  - \mathbb{E}[J_{t}^{(2)}]}{L_t}  \right) = 0, \quad \text{a.s.}
\]
The proof proceeds similarly to the proof of Theorem 1(3) of \cite{Liptser1980},  with $M_t^{(1)} = J_t^{(1)}  - \mathbb{E}[J_t^{(1)}]$ and $M^{(2)}_t = J_t^{(2)}  - \mathbb{E}[J_t^{(2)}]$ therein. 

Let $m_t :=  \int_{0}^{t} \int_{- \infty}^{-1} x/(1+L_s) \mathbbm{1}_{ \{|x| \leq 1+ L_s \}}  \{ N_{X}(dx,ds)  - \Pi_s(dx) ds)  \}$. Assumption \eqref{condition for intensity measure against the big jumps} ensure that $\langle m\rangle_\infty < \infty$. Then, by Theorem 1(1) of \cite{Liptser1980}, it follows that $M^{(2)}_t/L_t \xrightarrow[t\to\infty]{a.s.} 0$. By assumption \eqref{condition for expectation of big jumps over A_t heading to 0}, we also get that $ \mathbb{E}[J_{t}^{(1)}]/L_t  \to 0$ as $t\to\infty$. We are left to show $ J_{t}^{(1)}/L_t  \xrightarrow[t\to\infty]{a.s.} 0$. This holds because assumption \eqref{condition for intensity measure against the big jumps} implies that $\sum_{t \geq 0} \mathbbm{1}_{\{|\Delta M^{(1)}_t|>1+L_t\}} < \infty$ a.s. \cite[Theorem 3]{KabanovLipsterShiryaev1979}, which in particular implies $|J_{\infty}^{(1)}|< \infty$  a.s. Finally, we get that
   \[
     \lim\limits_{t \to \infty}  \left( \frac{ J_t  - \mathbb{E}(J_t)}{A_t} \right) =  \lim\limits_{t \to \infty}  \left( \frac{ J_t  - \mathbb{E}(J_t)}{L_t} \frac{L_t}{A_t} \right) = 0, \quad \text{a.s.}
    \]
    \item 
     From \eqref{SLLN cts small jump 0 limit}, we know that the continuous and small jump parts vanish. We are left to show that $J_t/A_t$ also goes to 0 in the limit. But $L_\infty<\infty$, which implies $\sum_{t \geq 0} \mathbbm{1}_{\{|\Delta J_t|>1\}} = \int_{0}^{\infty} \int_{ \mathbb{R}/(-1, 0)} N_{X}(dx,ds)  < \infty$ a.s. \cite[Theorem 3]{KabanovLipsterShiryaev1979}, and because $|\Delta J_t|< \infty$ almost surely for any $t>0$, then we also have $\sum_{t \geq0} |\Delta J_t| \mathbbm{1}_{\{|\Delta J_t|>1\}} < \infty$, hence $J_\infty < \infty$ a.s., and the result follows.  
    \end{enumerate}
\end{proof}
\begin{remark}
    In the case of spectrally negative L\'evy processes (see Section \ref{section sepctrally negative levy}), conditions \eqref{condition for intensity measure against the big jumps} and \eqref{condition for expectation of big jumps over A_t heading to 0} are satisfied whenever \eqref{assumption finite moment big jumps} holds. Indeed, in this case $L_t = C t$ for some $C>0$, leading to
\[
\begin{aligned}
    \int_{0}^{\infty} \int_{- \infty}^{-1}  \frac{x^2}{(1+Cs)^2} \mathbbm{1}_{ \{|x| \leq 1+ Cs \}}   \Pi(dx) ds
   &=  \frac{1}{C} \int_{- \infty}^{-1} |x| \Pi( dx) < \infty.
\end{aligned}
\]
By Fubini-Tonelli theorem, we get
\[
\begin{aligned}
    \int_{0}^{\infty} \int_{- \infty}^{-1} \mathbbm{1}_{ \{|x| > 1+ Cs \}}   \Pi(dx) ds 
    =   \frac{1}{C} \int_{- \infty}^{-1} (|x| - 1) \Pi( dx) < \infty,
\end{aligned}
\]
 and so \eqref{condition for intensity measure against the big jumps} holds. Also the function $r \to  \int_{|x| > r }  |x| \; \Pi(dx) $ is non-increasing, finite for $r \geq 1$ by \eqref{assumption finite moment big jumps}, and tends to 0 as $r \to \infty$. It follows that
\[
\begin{aligned}
     \lim\limits_{t \to \infty} \frac{1}{Ct}\int_{0}^{t}  \int_{- \infty}^{-1} |x|  \mathbbm{1}_{ \{|x| > 1+ Cs \}} \Pi(dx) ds  =  \frac{1}{C}  \lim\limits_{S \to \infty} \frac{1}{S}  \int_{1}^{1+ S} \int_{|x| > r }  |x| \; \Pi(dx)  dr = 0,
\end{aligned}
\]
and \eqref{condition for expectation of big jumps over A_t heading to 0} follows. We mention that although our result in Theorem \ref{thm SLLN for PII}(i) includes the case of L\'evy processes, the assumption \eqref{assumption finite moment big jumps} can be relaxed as the classical SLLN can be used to derive the result, see \cite[Theorem 7.2]{kyprianou2014fluctuations}.
\end{remark}
We now give the main result of this paper, which investigates the asymptotic behaviour of the mixture of
exponential martingales under $\mathbbm{P}$ and the tilted measure
$\mathbbm{P}^{\theta_0}$, where $\theta_0>0$.
Recall that, under $\mathbbm{P}^{\theta_0}$, the process $X$
remains a PII with Laplace exponent
\[
    \psi^{\theta_0}(t,\theta)
    =\psi(t,\theta+\theta_0)-\psi(t,\theta_0),
    \qquad \theta\geq0.
\]
It follows from the L\'evy--Khintchine representation that
the corresponding characteristic triplet
$(B^{\theta_0},C^{\theta_0},\nu^{\theta_0})$ is given by
\begin{equation}
    \label{eq tilted characteristic triplet PII}
    \begin{aligned}
    B_t^{\theta_0}
    &=B_t+\theta_0 C_t
    +\int_0^t\int_{-1}^{0}
    x\left(e^{\theta_0x}-1\right)\Pi_s(dx)\,ds,\\
    C_t^{\theta_0}
    &=C_t,\\
    \nu_t^{\theta_0}(dx)
    &=\int_0^t\Pi_s^{\theta_0}(dx)\,ds,
    \qquad
    \Pi_s^{\theta_0}(dx):=e^{\theta_0x}\Pi_s(dx).
    \end{aligned}
\end{equation}
Accordingly, we introduce the set of deterministic functions
\[
    \Lambda^{\theta_0}
    :=\left\{
    (C_t)_{t\geq0},
    (\widetilde{M}_t^{\theta_0})_{t\geq0},
    (L_t^{\theta_0})_{t\geq0}
    \right\},
\]
where
\begin{equation}
    \label{eq tilted lambda characteristics}
    \begin{aligned}
    \widetilde{M}_t^{\theta_0}
    &:=\int_0^t\int_{-1}^{0)}
    x^2e^{\theta_0x}\Pi_s(dx)\,ds,\\
    L_t^{\theta_0}
    &:=\int_0^t\int_{-\infty}^{-1}
    e^{\theta_0x}\Pi_s(dx)\,ds.
    \end{aligned}
\end{equation}
The notion of a leading term of $\Lambda^{\theta_0}$ is defined
in the same manner as that of $\Lambda$.
Furthermore, we denote the total characteristic mass under
$\mathbbm{P}^{\theta_0}$ by
\[
    S_t^{\theta_0}
:=C_t+\widetilde{M}_t^{\theta_0}+L_t^{\theta_0}.
\]
Since $e^{\theta_0x}\leq1$ for $x\leq0$, we have
\begin{equation}
    \label{eq comparison tilted characteristic mass}
    S_t^{\theta_0}\leq S_t^0
    \qquad t\geq0.
\end{equation} 
Finally, observe that the finite first-moment condition
\eqref{assumption finite moment big jumps} is automatically
satisfied under $\mathbbm{P}^{\theta_0}$, since
\[
    \int_0^t\int_{-\infty}^{-1}
    |x|\Pi_s^{\theta_0}(dx)\,ds
    =
    \int_0^t\int_{-\infty}^{-1}
    |x|e^{\theta_0x}\Pi_s(dx)\,ds\leq
    \left(\sup_{x\leq-1}|x|e^{\theta_0x}\right)L_t
    <+\infty,
    \quad t>0.
\]

\begin{theorem} \label{thm asym PII martingale}
\begin{enumerate}[label=(\roman*)]

\item Let $\theta_0>\theta^*/2$, where $\theta^*$ is defined by
\eqref{eq definition theta star}, and let $A^{\theta_0}$ be a
leading term of $\Lambda^{\theta_0}$ satisfying
$A_\infty^{\theta_0}=+\infty$.
Suppose that the assumptions of either part~\textup{(i)} or
part~\textup{(ii)} of Theorem~\ref{thm SLLN for PII} hold
for the process $X$ under $\mathbbm{P}^{\theta_0}$, with
$\Pi_s$, $L$ and $A$ replaced by $\Pi_s^{\theta_0}$,
$L^{\theta_0}$ and $A^{\theta_0}$, respectively.
Then
\begin{equation}\label{Theo3.4ia}
    \mathbbm{P}^{\theta_0}\left(
    \lim_{t\to\infty}f(X_t,t)=+\infty
    \right)=1.
\end{equation}
Moreover, under $\mathbbm{P}$, we have
    \begin{equation} \label{PII martingale main convergence equation}
    \begin{aligned}
         & f( X_t, t) \xrightarrow[t \to \infty]{ \text{a.s}}  0. \\
    \end{aligned}
\end{equation}

\item Let $A$ be a leading term of $\Lambda$.
If $A_\infty<+\infty$, then
\[
    0<\lim_{t\to\infty}f(X_t,t)<+\infty,
    \qquad\mathbbm{P}\text{-a.s.}
\]
\end{enumerate}
\end{theorem}   
The proof of this result is given in Section \ref{section proof theorem 3.3}.
\begin{remark} \label{remark PII to exponential Levy convergence}
    We point out that in the case of L\'evy processes, parts (i) and (ii) of Theorem \ref{thm asym PII martingale} hold without the assumptions \eqref{assumption finite moment big jumps}, \eqref{condition for intensity measure against the big jumps} and \eqref{condition for expectation of big jumps over A_t heading to 0}, because we already have access to SLLN in this setting \cite[Theorem 7.2]{kyprianou2014fluctuations}.
\end{remark}

\section{Martingale functions and tail distributions of LPT} \label{section theorem proofs}
 The aim of this section is to find a representation of non-negative solutions of the Kolmogorov backward differential equations  of PII in terms of LPTs.
\begin{theorem} \label{thm dynkin type BVP}
 Let $(X_t)_{t \geq 0}$ be a one-dimensional real-valued spectrally negative semimartingale process with independent increments, with $X_0 =0$ and characteristic triplet $(B, C, \nu)$. Let $f \in \mathcal{C}^{\infty}(\mathbb{R}^+)$ with $f(0)>0$, $D^f = \{(x,t) \; ; \; x \leq f(t)\}$ and let $a \in \mathbb{R}^+$. If there exists a non-negative bounded $C^{1,2}$ function $v : D^f \mapsto \mathbb{R}^+$ such that it solves the following boundary value problem (BVP)
\begin{equation} \label{bvp dynkin style}
 \mathcal{\underline{H}}(f) = 
\begin{cases}
  \frac{\partial}{\partial t}v(x,t) +  \mathcal{L}_t v(x,t) = 0 \; \; \; \; \text{on}\; D^f;\\      
  v(f(t),t)= a \quad \text{for all} \; t>0, \\
\end{cases}
\end{equation}
where $\mathcal{L}_t$ is given by \eqref{infinitesimal operator of PII}, and
\begin{equation} \label{martingale regularity brownian squared condition}
    \mathbb{E}\left[ \int_{0}^{t} c_s \left(\frac{\partial}{\partial x} v(X_s,s) \right)^2 ds \right] < \infty \quad \quad  \forall  t>0,
\end{equation}
then such solution to the BVP is
\begin{equation} \label{v function main result}
          v(x,t) = \mathbb{E} \left[Y_{\infty} \mathbbm{1}_{\{ \sigma^f \leq t\}} \; \big| \; X_t = x \right] + a \; \mathbb{P}( \sigma^f > t| \; X_t = x),
\end{equation}
where $Y_\infty :=  \lim\limits_{t \to \infty}v(X_t,t)$ a.s. is an almost surely finite random variable with finite expectation. 
If $Y_\infty = c \in \mathbb{R}^+$, then the solution simplifies to
\begin{equation} \label{v function with limit c main result}
    v(x,t) = c + (a - c) \; \mathbb{P}( \sigma^f > t| \; X_t = x).
\end{equation}
Moreover,
\begin{equation} \label{v function tail of LPT main result}
a \mathbb{P}( \sigma^f \leq t) = \mathbb{E}\left[(a - v(X_t,t)) \mathbbm{1}_{\{X_t \leq f(t) \}} \right] + \mathbb{E}\left[ Y_{\infty} \mathbbm{1}_{\{ \sigma^f \leq t \}} \right].
\end{equation}
\end{theorem}
\begin{proof}[Proof of theorem \ref{thm dynkin type BVP}]
 Suppose $z(x,t)$ is a $C^{1,2}$ solution to  \eqref{bvp dynkin style}. Then by It\^{o}'s formula and \eqref{Levy-ito path decomposition PII}, for any $t>0$, we get
 \[
\begin{aligned}
        z(X_{t \wedge T_{0}^{f} }, t \wedge T_{0}^{f}) & = z(X_0,0) + \int_{0}^{t \wedge T_{0}^{f}} \frac{\partial}{\partial s} z(X_s,s) ds
        + \int_{0}^{t \wedge T_{0}^{f}}  \frac{\partial}{\partial x} z(X_{s^{-}},s) dX_s \\
        & + \int_{0}^{t \wedge T_{0}^{f}} \frac{1}{2} c_s \frac{\partial^2}{\partial x^2}  z(X_s,s) ds \\
        & +   \int_{0}^{t \wedge T_{0}^{f}} \int_{- \infty}^{0} \left( z(X_{s^{-}} + x,s) - z(X_{s^{-}},s) -  x \frac{\partial}{\partial x} z(X_{s^{-}},s) \right) N_X (dx, ds).
  \end{aligned}
\]
Now, using the L\'evy–It\^{o} path decomposition \eqref{Levy-ito path decomposition PII} and simplifying we get
\begin{equation} \label{equation main theorem PII ito formula}
    \begin{aligned}
        z(X_{t \wedge T_{0}^{f} }, t \wedge T_{0}^{f}) & = z(X_0,0) + \int_{0}^{t \wedge T_{0}^{f}} \sqrt{c_s} \ \frac{\partial}{\partial x} z(X_s,s) dW_s \\
        & + \int_{0}^{t \wedge T_{0}^{f}} \int_{- \infty}^{0} (z(X_{s^{-}} + x,s) - z(X_{s^{-}},s)) (N_X (dx, ds) - \Pi_s(dx) ds) \\
        & +  \int_{0}^{t \wedge T_{0}^{f}} \left(\frac{\partial}{\partial s} z(X_s,s) + \mathcal{L}_s z(X_s,s) ds  \right).
  \end{aligned}
\end{equation}
Now, the last integral on the right hand side (rhs) of \eqref{equation main theorem PII ito formula} vanishes due to the first condition of \eqref{bvp dynkin style}. 
Taking expectation on both sides of \eqref{equation main theorem PII ito formula}, the first and second integrals on the rhs are also 0 due to the boundedness of $z$ and \eqref{martingale regularity brownian squared condition}, hence $z$ is a martingale function. 

Now, let $x \leq f(t)$ and $s \geq t$. By the optional stopping theorem, we have
  \[ 
    \begin{aligned}
           z(x,t) & = \mathbb{E} \left[z(X_{s \wedge T_{t}^{f}}, s  \wedge T_{t}^{f}) \; \big | \; X_t=x\right] \\
           & =\mathbb{E} \left[z(X_{s}, s) \; \mathbbm{1}_{\{s \leq T_{t}^{f}\}} \big | \; X_t=x\right] + \mathbb{E} \left[z(X_{T_{t}^{f}}, T_{t}^{f}) \; \mathbbm{1}_{\{T_{t}^{f} < s\}} \; \big | \; X_t=x\right]
           \\
           & = \mathbb{E} \left[ z(X_{s}, s) \mathbbm{1}_{ \{ s \leq  T_{t}^{f} \} }  \big| \; X_t=x \right] + \mathbb{E} \left[z(f( T_{t}^{f}), T_{t}^{f}) \mathbbm{1}_{ \{ T_{t}^{f} < s  \}} \; \big | \; X_t=x \right] \\
           & = \mathbb{E} \left[ z(X_{s}, s) \mathbbm{1}_{ \{ s \leq  T_{t}^{f} \} } \big| \; X_t=x \right] + a\; \mathbb{P}( T^f_{t} < s| \; X_t = x),
    \end{aligned}
  \]  
 where in the last equality we used the second condition of \eqref{bvp dynkin style}. Now, $z$ is bounded, so by letting $s \to \infty$ and using dominated convergence theorem, we get
\[
z(x,t) = \mathbb{E} \left[Y_{\infty} \mathbbm{1}_{\{ T^f_{t}=+ \infty\}} \; \big| \; X_t = x \right] + a \; \mathbb{P}( T^f_{t} < \infty| \; X_t = x),
\]
where $Y_\infty :=  \lim\limits_{s \to \infty}z(X_s,s)$ a.s. As $z(X_s,s)$ is a non-negative martingale, by Doob's martingale convergence theorem, $Y_\infty$ exists, it has finite expectation, and hence it is almost surely finite. We obtain \eqref{v function main result} by proving the identity 
\[
\{ T^f_{t} < \infty \} = \{ \sigma^f > t \} \quad a.s.
\]
This identity is a consequence of the properties of supremum of infimum over sets. Indeed, for any arbitrary path $\omega \in \Omega$, define $A_{s,t}(\omega)=\{s \leq r < t;\; X_r(\omega) \geq f(r) \}$. For $t>0$,
\[
A_{0, \infty}(\omega) = A_{0,t}(\omega) \bigcup A_{t, \infty}(\omega),
\]
where $ A_{0,t}(\omega) \bigcap A_{t, \infty}(\omega) = \emptyset $. Then 
\[
\inf  A_{t, \infty}(\omega) \neq \emptyset \quad \Longleftrightarrow \sup A_{0, \infty}(\omega) \in  A_{t, \infty}(\omega).
\]
Furthermore,
\[
\begin{aligned}
    \mathbb{E}\left[ v(X_t,t) \mathbbm{1}_{\{X_t \leq f(t) \}} \right] & =  \mathbb{E}\left[ Y_{\infty} \mathbbm{1}_{\{ \sigma^f \leq t \}}   \mathbbm{1}_{\{X_t \leq f(t) \}}  \right] + a \mathbb{E}\left[ \mathbbm{1}_{\{ \sigma^f > t \}}     \mathbbm{1}_{\{X_t \leq f(t) \}}  \right] \\
    & =  \mathbb{E}\left[ Y_{\infty} \mathbbm{1}_{\{ \sigma^f \leq t \}}  \right] + a \mathbb{P}(X_t \leq f(t)) - a \mathbb{P}(\sigma^f \leq t),
\end{aligned}
\]  
where we used $\{\sigma^f \leq t, X_t \leq f(t) \} = \{\sigma^f \leq t \}\setminus\{\sigma^f \leq t, X_t > f(t) \}  =  \{\sigma^f \leq t \}$ a.s. Then, \eqref{v function tail of LPT main result} follows. 
\end{proof}

\begin{remark}
A sufficient condition for \eqref{martingale regularity brownian squared condition} to hold is
\begin{equation} \label{martingale function growth condition}
   \left| \frac{\partial v}{\partial x} (x,t) \right| \leq e^{(1+x)  k(t)}, \quad \quad  \forall  t>0 \; \text{and} \; x \in \mathbb{R},
 \end{equation}
 where $k$ is a bounded function on every compact subset of $\mathbb{R}^+$. Indeed, if \eqref{martingale function growth condition} holds, then
\begin{eqnarray*}
    \mathbb{E}\left[ \int_{0}^{t} c_s \left(\frac{\partial}{\partial x} v(X_s,s) \right)^2 ds \right] 
    & \leq& \mathbb{E}\left[ \int_{0}^{t} c_s e^{2(1+X_s) k(s)} ds  \right]  < \infty.
\end{eqnarray*}
A condition similar to \eqref{martingale function growth condition} was used in Theorem 3 of \cite{lai1974martingales} to determine  conditions for smooth space-time functions to be harmonic for general diffusion processes.
    
\end{remark}

\begin{remark}
  In the case of continuous martingales, \eqref{v function main result} appeared in Corollary 3.5 of \cite{cheridito2012processes}, while Robbins and Siegmund \cite{robbins1970boundary} gave an expression similar to \eqref{v function main result}, where they assumed $Y_\infty=0$. Moreover, they made a remark that martingales with paths possessing the property (*)  introduced in Remark (d) at the end of Section 3 therein also satisfy their theorem, which includes c\`adl\`ag processes that jump only downwards.  The continuous version also appears as problem 3.28 of \cite{karatzas1991brownian} and exercise II.3.12  of \cite{revuzyor1999continuous}. More references on connections between LPT and martingales can be found in \cite{madan2008blackscholes, nikeghbali2008onhonest, NikeghbaliYor2006doobsmaximal}. 
\end{remark}

\begin{remark}
    If $Y_\infty=c \in \mathbb{R}^+$ and the semi-group densities of $X$ is known, then the expectation on the rhs of \eqref{v function tail of LPT main result} can be simplified more to obtain a simpler expression for the distribution function of $\sigma^f$ in \eqref{v function tail of LPT main result}. In the BM case, this was done in (ii) of \cite[Theorem 1]{robbins1970boundary}.  
\end{remark}

\subsection{The Brownian motion case: from FPTs to LPTs} \label{section PII BM pre}

Here, we briefly discuss the case where $\psi(t, \theta) = (\theta^2/2) t$, i.e., the underlying process is a standard BM. The LPTs in this setting, although not referred to them as LPTs, were thoroughly investigated in \cite{robbins1970boundary, robbins1973statistical, lerche1986boundary}.  We denote by $\mathcal{C}^{\infty}(E)$ the space of infinitely continuously differentiable functions on $E \subseteq \mathbb{R}$, and say that $g$ is an upper-class function at infinity (resp. zero) if 
\[
\mathbb{P}\left( X_t < g(t) \;\text{for large (resp. small) enough} \; t \right) =1,
\]
and lower-class function at infinity (resp. zero) if 
\[\mathbb{P}\left( X_t > g(t) \; \text{for large (resp. small) enough} \; t \right) =1.
\]
For a BM, Robbins and Siegmund \cite{robbins1973statistical} investigated the non-negative solutions of the backward heat equation. By using their results, we get the following proposition which further develops the results of Theorem \ref{thm dynkin type BVP}. 
\begin{proposition}

Let $(X_t)_{t \geq 0}$ be a BM with $X_0=0$. {Let $g \in \mathcal{C}^{\infty}(\mathbb{R}^+)$ satisfy either $\lim\limits_{t \to 0^+} t g(1/t)>0$ or be an upper-class function at infinity, monotone increasing and concave. Let $D^g = \{ (x, t ) \; ; \; x \leq g(t) \}$} and the family $(p_t(x,y))_{t \geq 0}$ for $x,y \in \mathbb{R}$, be the transition density functions of the BM. Then, the following BVP  
\begin{equation} \label{bvps backward time-inversion}
\tilde{\mathcal{H}}(g) = 
\begin{cases}
  \frac{\partial}{\partial t} v(x,t)  +  \frac{1}{2}\frac{\partial^2}{\partial x^2}v(x,t) = 0 \; \; \; \; \text{on}\; D^{g};\\ 
  v(g(t),t)=0 \; \; \; \; \; \text{for all} \; t>0; \\
  \lim\limits_{t \to 0} \{ p_t(0,x)v(x/t,1/t) \} = \delta_{0}(x) \; \; \; \; \forall \; x \in (- \infty,\;  \lim\limits_{t \to 0^+} t g(1/t)].
\end{cases}
\end{equation}
has a unique non-negative bounded $C^{1,2}$ solution $v: D^g\to\mathbb{R}^+$ given by
\begin{equation} \label{BVP backward 1-v unique from}
    v(x,t) = 1 - \int_{0}^{+ \infty} \exp\bigg(yx - \frac{1}{2} y^2 t \bigg) \mu(dy),
\end{equation}
where $\mu$ is a positive $\sigma$-finite measure defined on $\mathbb{R}^+$ satisfying 
\[
\int_{0}^{+ \infty} e^{-  \frac{1}{2} y^2 t } \mu(dy) < \infty
\]
for all $t>0$, and $v$ admits the probabilistic representation 
\begin{equation} \label{BM f function equivalence to LPT}
         v(x,t) = \mathbb{P} \left( \sigma^{g} <  t \; \big| \; X_t = x \right).
\end{equation}
\end{proposition}
\begin{proof}
Let $X_t = W_t$ and set $f(t) =  t g(1/t)$. We start with the BVP associated with the FPTs. By assumption, $f \in \mathcal{C}^{\infty}(\mathbb{R}^+)$ satisfies either $f(0)>0$ or the following three properties: $f$ is an upper class function at zero; $f(t)/t$ is monotone decreasing; $f$ is concave.
Both sets of conditions ensure the existence and uniqueness of solutions to the forward heat equation, expressed by  
\begin{equation}\label{bvps FPT BM}
    \mathcal{H}(f) : = 
\begin{cases}
  \frac{\partial}{\partial t}h(x,t)=  \frac{1}{2}\frac{\partial^2}{\partial x^2}h(x,t) \quad \text{on}\; D^f;\\      
  h(f(t),t)=0 \quad \text{for all} \; t>0; \\
  h(\cdot,0) = \delta_0(\cdot) \quad \text{on} \; (-\infty,f(0^+)),
  \end{cases}
\end{equation}
where $f(0^+) = \lim\limits_{t \downarrow 0}f(t)$, see Theorem 1.1 of \cite{lerche1986boundary} or Theorem 16 of \cite{friedman2008partial}. Notice that the second set of conditions on $f$ are needed whenever $f(0^+)=0$. It is known that $\mathcal{H}(f)$ has a unique solution $h$ which admits the following probabilistic representation
\begin{equation} \label{BVP BM probability solution representation}
      h(x,t)dx = \mathbb{P}\big(W_t \in dx,\; t<T^f\big),
\end{equation}
see Proposition 5.4.3.1 of \cite{Yorblancmethodforfinance2009} or Theorem 1.1 of \cite{lerche1986boundary}. We mention that the non-negative solutions of the heat equation was first analysed by Widder \cite{widder1944positive}. Using a known relation between the solutions $v$ and $h$ of the backward and forward heat equation, respectively, which goes back to Appell \cite{Appell1892surlequation} and can be found in equation 3.24 of \cite{karatzas1991brownian}, the two solutions can be related to each other through the following expression
\begin{equation} \label{backward forward heat relation}
    v(x,t) = \sqrt{\frac{2 \pi}{t}} e^{x^2/{2t}} \; h \left( \frac{x}{t}, \frac{1}{t} \right) \quad \Leftrightarrow \quad h(x,t) = \frac{1}{\sqrt{2 \pi t}} e^{-x^2/{2t}}  v\left( \frac{x}{t}, \frac{1}{t} \right), \quad 0<t<\infty, x \in \mathbb{R}.
\end{equation}
Now, set $g(t) = t f(1/t)$. Then, $v$ defined by \eqref{backward forward heat relation} solves the backward heat equation in \eqref{bvps backward time-inversion}. Combining \eqref{BVP BM probability solution representation} and \eqref{backward forward heat relation}, we then get
\[
v\left( \frac{x}{t}, \frac{1}{t} \right) = \frac{h(x,t)}{p_t(0,x)}  =   \mathbb{P}( t < T^f \; | \; W_t = x ).
\]
 By making use of the following space-time transform 
\begin{equation} \label{space-time transform BM}
    (x,t) \to \left( \frac{x}{t}, \frac{1}{t} \right),
\end{equation}
we further get
\[
v(x,t) = \mathbb{P} \left(\frac{1}{T^{f}} <  t \; \bigg| \; t W_{1/t} = x \right).
\]
Now, by the time-inversion property of the BM,
\begin{equation} \label{BM FPT LPT relation}
        T^{ f}  = \inf \{t>0;\ W_t \geq f(t) \}  \stackrel{\text{d}}{=}  \inf \{t>0;\ t W_{1/t} \geq f(t) \}  = \frac{1}{\sup \{t>0;\ W_t \geq t f(1/t) \}},
\end{equation}
where $ \stackrel{\text{d}}{=}$ denotes equality in distribution, and so we conclude that
\[
    v(x,t) = \mathbb{P} \left( \sigma^{g} <  t \; \big| \; W_t = x \right) 
\]
solves the backward heat equation.  Notice how the curves got transformed
\[
f(t) = t g(1/t) \quad \text{and} \quad g(t) = t f(1/t).
\]
Hence, by using the unique solution to $\mathcal{H}(f)$, and defining $v$ through \eqref{backward forward heat relation}, we get \eqref{bvps backward time-inversion}. Now, from \cite[Theorem 3]{robbins1973statistical}, we conclude that this unique solution has the form \eqref{BVP backward 1-v unique from}, which can be used to rewrite the function inside the limit of the third condition of $\tilde{\mathcal{H}}(g)$ as \[
p_t(0,x)v(x/t,1/t) = p_t(0,x) - \int_{0}^{\infty} p_t(y,x) \mu(dy),
\]
 making the Dirac delta condition clearer.
\end{proof}
\begin{remark}
    Relation \eqref{backward forward heat relation} between the solutions of Kolmogorov backward and forward equations can be generalised to processes with the time-inversion property on $\mathbb{R}$, which are Markov processes $\{(X_t)_{t \geq 0}, \mathbb{P}_{x} \}$ such that $\{(t X_{1/t})_{t \geq 0}, \mathbb{P}_{x}\}$ are homogeneous Markov processes. If their semi-group densities are absolutely continuous with respect to the Lebesgue measure, then up to scaling they are classified as the BM, Bessel processes and Dunkl processes. For more background on these processes, we refer to \cite{gallardo2005some, lawi2008towards, aylwin2017thesis}.
\end{remark}
\begin{remark}
    The third condition of the BVP \eqref{bvps backward time-inversion} ensures uniqueness, and we know that this solution has representation \eqref{BVP backward 1-v unique from}. This is in correspondence with Theorem 3 of \cite{robbins1973statistical}, which states that all non-negative solutions of the backward heat equation are martingale functions and are characterised by solutions of the form \eqref{BVP backward 1-v unique from}. 
In \cite{robbins1970boundary}, they derived the probabilistic representation \eqref{BM f function equivalence to LPT} by showing in Lemma 2 therein that for any $b \in \mathbb{R}$ and $ h \in \mathbb{R}^+$, 
\begin{equation} \label{equation robbins siegmund v(W_t,t) convergence to 0}
     v(W_t + b,t + h) \xrightarrow[t \to \infty]{a.s.} 1.
\end{equation}
However, they assumed the measure $\mu$ to be non-negative to compute boundaries explicitly, as they needed the martingale function \eqref{BVP backward 1-v unique from} to be monotonic in the space variable. Here, we can use the symmetrical property of the BM to conclude similarly its convergence to 1 for a $\sigma$-finite measure $\mu$ on $\mathbb{R}$.
However, in general, for processes other than those with the time-inversion property, finding a third condition in the BVP to ensure uniqueness is not straightforward.
\end{remark}

\begin{remark}
We emphasise that \eqref{condition finite exponential moments} is crucial for  \eqref{neweq} to hold. Indeed, there can be cases where \eqref{neweq} is not satisfied for all $t\leq t_0$ for $t_0\geq 0$, but $f(x,t)<\infty$ for $t>t_0$, so our result can be applied on that restricted domain. For example, considering the standard BM with $\mu(d \theta) = d \theta / \sqrt{2 \pi}$ and the measure defined on  $\mathbb{R}^+$, 
we get that $\lim\limits_{t \to 0}f(W_t,t) = +\infty$ if $W_0 \geq0$. Hence, the process cannot start from $t=0$, but for any $t>0$, we get a martingale and indeed $f(x, t)< \infty$ for all $x \in \mathbb{R}$ and $t >0$. See  Example 2 in Chapter 2 of \cite{lerche1986boundary} for a similar example when $\mu(d\theta)$ is defined on $\mathbb{R}$.
\end{remark}

\subsection{Mixtures of exponential martingale functions and related boundaries} \label{section exponential martingale PII}

Following Theorem \ref{thm dynkin type BVP}, we are seeking to find non-negative space-time martingales for our processes.

Now, for a fixed $t$, $f(x,t)$ is an increasing function in $x$ and grows to infinity, and so for any $a>0$, the equation
\begin{equation} \label{implicit PII}
   f(x,t)= a
\end{equation}
has a unique solution $x=\eta_a(t)$ for $t\geq 0$. By the increasing property of $f$ in $x$, $f(x,t) \leq a$ is equivalent to  $ x \; \leq \eta_a(t)$, which implies 
\begin{equation} \label{stopping time PII}
        T_{0}^{\eta_{a}} = \inf \{t > 0\ ; f(X_t,t) \geq a \}.
\end{equation}
Using the L\'evy–It\^o path decomposition \eqref{Levy-ito path decomposition PII} in $f(X_t,t)$, we see that the drift term $B_t$ cancels out with the drift inside $\psi(t, \theta)$ and hence it is of no significance in our analysis and we can always assume it to be zero when talking about $f(X_t,t)$.

\begin{proposition} \label{lemma boundary properties PII}
The boundaries $\eta_a$ have the following properties:
\begin{enumerate}[label=(\roman*)]
    \item Continuously differentiable;
    \item Monotone increasing if $\partial \psi/\partial{t}>0$ for all $t >0$ and each $\theta>0$;
    \item Concave if $t \to \psi(t,\theta) $ is concave for each fixed $\theta>0$;
    \item Suppose that an
admissible normaliser $h$ of $\psi$ exists, with corresponding function $g$ as in Definition \ref{def:admissible}. 
Let $\theta^*$ be defined by
\eqref{eq definition theta star}. 
If $\theta^*=0$ and $g'_+(0)$ is finite, assume additionally
that
\begin{equation}
    \label{eq convergence normalised derivative at zero}
    \frac{\psi'_{\theta}(t,0)}{h(t)}
    \dto g'_+(0).
\end{equation}
When $g'_+(0)=-\infty$, this convergence follows automatically
from the convexity of $\psi(t,\theta)$ in $\theta$ for a fixed $t>0$. Then, for every $a>0$,
\begin{equation}
    \label{eq asymptotic behaviour of boundaries}
    \lim_{t\to\infty}\frac{\eta_a(t)}{h(t)}
    =
\lim_{\theta\downarrow\theta^*}\frac{g(\theta)}{\theta}
    =
    \begin{cases}
    \displaystyle\frac{g(\theta^*)}{\theta^*},
        & \theta^*>0,\\[8pt]
        g'_+(0),
        & \theta^*=0.
    \end{cases}
\end{equation}
The limits are understood in the extended real sense when
$\theta^*=0$ and $g'_+(0)=-\infty$.
Note that the limiting value is independent of $a$.  
\end{enumerate}
\end{proposition}
\begin{proof}
\begin{enumerate}[label=(\roman*)]
     \item These boundaries are solutions to the implicit equation (\ref{implicit PII}), so the result follows by the implicit function theorem.  
    \item  Differentiating $f(\eta_a(t) , t) = a$ with respect to $t$, we can justify differentiation under the integral by the dominated convergence theorem, and rearranging the terms, we get
    \[
   \eta'_a(t) = \frac{\int_{0}^{\infty} \left(\frac{\partial }{\partial t} \psi(t, \theta) \right) e^{ \eta_a(t) \theta - \psi(\theta)t} F(d \theta)}{\int_{0}^{\infty} \theta e^{ \eta_a(t) \theta - \psi(\theta)t} F(d \theta)} > 0.
    \]
     \item We proceed with a proof by contradiction. Assume $\eta_a$ is not concave. Then, there exist $x,y \in \mathbb{R^+}$ and $\alpha \in [0,1]$ such that
    \[
    \eta_a((1-\alpha)x + \alpha y) < (1 - \alpha) \eta_a (x) + \alpha \eta_a(y).\] Now, for $ \theta > 0$, we have
    \[
   \theta \eta_a((1-\alpha)x + \alpha y) - \psi(((1-\alpha)x+\alpha y), \theta) < \theta (1 - \alpha) \eta_a(x) + \theta \alpha \eta_a(y) - (1-\alpha) \psi(x,\theta) - \alpha \psi( y,\theta),
    \]
    where we used the concavity of $\psi$ in $t$. Taking exponentials from both sides and then integrating with respect to the measure $F$, we get the left hand side  equals $a$ from the implicit equation (\ref{implicit PII}), and so the following inequality 
    \[
  a < \int_{0}^{\infty} \left(e^{ \theta \eta_a(x) - \psi(x,\theta)} \right)^{(1-\alpha)} \left(e^{ \theta \eta_a(y) - \psi(y,\theta)} \right)^{\alpha} F(d \theta)
    \]
    holds. Setting $1/p = 1 - \alpha$ and $1/q= \alpha$, we get that $1/p+1/q = 1$, and so by H\"{o}lder's inequality, we have
        \[
  a < \left(\int_{0}^{\infty} e^{ \theta \eta_a(x) - \psi(x,\theta) }  F(d \theta) \right)^{(1-\alpha)} 
  \left( \int_{0}^{\infty} e^{ \theta \eta_a(y) - \psi(y,\theta)} F(d \theta) \right)^{\alpha} = a^{(1- \alpha)} a^{\alpha} = a,
    \]
    which is a contradiction.
\item  Since $\psi(t,\theta)$ is convex in $\theta$ and $\psi(t,0)=0$, the function
\[
r_t(\theta):=\frac{\psi(t,\theta)}{\theta h(t)},
\qquad \theta>0,
\]
is nondecreasing. Its pointwise limit as $t\to\infty$,
$r(\theta):=g(\theta)/\theta$, is therefore also nondecreasing. Moreover, as a pointwise limit of convex functions, $g$ is
convex and hence continuous on $(0,\infty)$, with $g(0)=0$. Note also that, by convexity of $\psi(t,\theta)$ in $\theta$,
\[
    \limsup_{t\to\infty}
    \frac{\psi'_\theta(t,0)}{h(t)}
    \leq\inf_{\theta>0}\frac{g(\theta)}{\theta}
    =g'_+(0).
\]
Thus, \eqref{eq convergence normalised derivative at zero}
holds automatically when $g'_+(0)=-\infty$.
Set
\[
c:=\inf_{\theta>\theta^*}
r(\theta)
=\lim_{\theta\downarrow\theta^*}r(\theta).
\]
Suppose first that $c$ is finite. For $F$-almost every $\theta>0$,
convexity gives
\[
    r_t(\theta)\geq
    \begin{cases}
        r_t(\theta^*),&\theta^*>0,\\[6pt]
        \displaystyle\frac{\psi'_\theta(t,0)}{h(t)},
        &\theta^*=0.
    \end{cases}
\]
In either case, the lower bound converges to $c$ as $t\to\infty$ 
by admissibility of $h$ when $\theta^*>0$
and by \eqref{eq convergence normalised derivative at zero}
when $\theta^*=0$. Hence, for any $q<c$ and all sufficiently large $t$,
\[
r_t(\theta)\geq\frac{q+c}{2}
\qquad\text{for }F\text{-almost every }\theta.
\]
Consequently, by dominated convergence,
\[
\begin{aligned}
f(qh(t),t)
=\int_0^\infty
e^{h(t)\theta(q-r_t(\theta))}\,F(d\theta)
\leq\int_0^\infty
e^{-(c-q)\theta h(t)/2}\,F(d\theta)
\dto 0.
\end{aligned}
\]
On the other hand, for any $q>c$ and  $A_q:=\{\theta>0:r(\theta)<q\}$,  we have
$F(A_q)>0$. 
For every $\theta\in A_q$, we have
$r_t(\theta)\to r(\theta)<q$ as $t\to\infty$.
Since $\theta>0$ and $h(t)\to\infty$, it follows by Fatou's lemma,
\[
\begin{aligned}
\liminf_{t\to\infty} f(qh(t),t)
&\geq
\int_{A_q}
\liminf_{t\to\infty}
e^{h(t)\theta(q-r_t(\theta))}\,F(d\theta)=+\infty.
\end{aligned}
\]
Since $f(\cdot,t)$ is strictly increasing and
$f(\eta_a(t),t)=a>0$, it follows that, for any $q<c<q'$ and
all sufficiently large $t$,  $q<{\eta_a(t)}/{h(t)}<q'$. 
Letting $q\uparrow c$ and $q'\downarrow c$ yields $\lim_{t\to\infty}{\eta_a(t)}/{h(t)}=c$. If $c=-\infty$, the second comparison holds for every
$q\in\mathbb R$, giving the same conclusion in the extended
sense. Finally, continuity of $g$ on $(0,\infty)$ and $g(0)=0$
give
\[
c=
\begin{cases}
\displaystyle\frac{g(\theta^*)}{\theta^*},
&\theta^*>0,\\[6pt]
g'_+(0),
&\theta^*=0.
\end{cases}
\]
\end{enumerate}
\end{proof}
\begin{remark} $f(X_t,t)$ is a non-negative martingale, hence by Doob's forward martingale convergence theorem,  $\lim\limits_{t \to \infty}f(X_t,t)$ exists and is finite almost surely. Hence, if it converges in probability, then it also converges almost surely. Moreover, if $f(X_t,t)$ converges to a constant $c$, then it cannot be a uniformly integrable martingale. Indeed if it were, then $f(X_t,t) = \mathbb{E}[Y_\infty \; | \; \mathcal{F}_t] = c$, where $Y_{\infty} = \lim\limits_{t \to \infty}f(X_{t},t)$ a.s., see Theorem 1.4.1   of \cite{liptser2012theory}.
\end{remark}
\noindent Applying Theorem \ref{thm dynkin type BVP} to $f(x,t) $ with boundaries defined through \eqref{implicit PII}, we get the following corollary.
\begin{corollary} \label{corollarly probability expression}
For any $x, t,a$ such that $f(x,t)<a < \infty$, we have
    \[
      f(x,t) = \mathbb{E} \left[Y_{\infty} \mathbbm{1}_{\{ \sigma^{\eta_{a}} \leq t \}} \; \big| \; X_{t} = x \right] + a \; \mathbb{P}( \sigma^{\eta_{a}}> t | \; X_{t} = x),
    \]
    where $Y_{\infty} = \lim\limits_{t \to \infty}f(X_{t},t)$ a.s.
\end{corollary}
As noticed in Theorem \ref{thm dynkin type BVP}, if $Y_\infty$ is a constant, then we obtain simpler probabilistic expressions in terms of LPTs. 
\begin{corollary} \label{corollary PII LPT expression with limit being 0}
Let x,t,a be such that $f(x, t) < a < \infty$. Under  condition (i) or (ii) of Theorem \ref{thm SLLN for PII}, we have
    \[
      f(x,t) = a \; \mathbb{P}( \sigma^{\eta_{a}}> t | \; X_{t} = x).
    \]
\end{corollary}
\begin{example} \label{example diract measure theta_1}
    Consider $F(d \theta) = \delta_{\theta_1}$ for some $\theta_1 >0$. Then, 
    \[
 e^{\eta_a(t) \theta_1 - \psi(t, \theta_1)} = a \; \; \; \Leftrightarrow \; \; \; \eta_a(t) = \frac{\psi(t,\theta_1)}{\theta_1} + \frac{\ln{a}}{\theta_1}.
    \]
By Corollary \ref{corollarly probability expression},
\[
\frac{1}{a} \mathbb{E} \left[Y_{\infty} \mathbbm{1}_{\{ \sigma^{\eta_{a}} \leq t\}} \; \big| \; X_{t} = x \right] +  \; \mathbb{P}( \sigma^{\eta_{a}}> t| \; X_{t} = x) =   \frac{1}{a} \left(  e^{ \theta_1 x - \psi(t, \theta_1)} \right).
\]
Now, suppose that for each $\theta>0$, $|\psi(t,\theta)| \to +\infty$ as $t \to +\infty$. We know by Doob's martingale convergence theorem, that, for $0 \leq \alpha \leq 1$,
    \[
   e^{\alpha \theta_1  X_t - \psi(t, \alpha \theta_1)} \xrightarrow[t \to \infty]{\text{a.s}} Z < \infty. 
    \]
  Thus, we get
    \[
     e^{ \theta_1  X_t -  \psi(t, \theta_1)} =  e^{ \theta_1  X_t - \frac{1}{\alpha} \psi(t, \alpha \theta_1) }  e^{ \frac{1}{\alpha} \psi(t, \alpha \theta_1)-  \psi(t, \theta_1)}  \xrightarrow[t \to \infty]{a.s} Z^{1/\alpha} \left( \lim\limits_{t \to \infty}  e^{ \frac{1}{\alpha}  ( \psi(t, \alpha \theta_1)  - \alpha \psi(t,\theta_1)  )} \right)=0,
    \]
    where we used the fact that $ \psi(t, \alpha \theta) < \alpha \psi(t, \theta)$, which follows from the strict convexity of the Laplace exponent. In the discrete time setting, a similar argument is given for a sequence of identically distributed random variables \cite{neveu1975discrete}. 
    Hence, in this case $Y_\infty = 0$ a.s. and
    \[
\mathbb{P}( \sigma^{\eta_{a}}> t \;| \; X_{t} = x) =    a^{-1} e^{ \theta_1 x - \psi(t, \theta_1)}.
\]
\end{example}
\begin{example} Consider 
$F(d \theta) = \delta_{\theta_1}+ c \delta_{2 \theta_1}$ for $\theta_1>0$ and $c$ non-negative. Then,
\[
 \int_{0}^{\infty} e^{\eta_a(t) \theta - \psi(t,\theta)} F(d \theta) = a \; \; \; \Leftrightarrow \; \; \;  \frac{e^{\eta_a(t) \theta_1}}{e^{\psi(t,\theta_1)}} + \frac{c(e^{\eta_a(t) \theta_1})^2}{e^{\psi(t,2\theta_1)}} = a.
\]
Solving this quadratic equation gives us
\[
\eta_a(t) = \frac{1}{\theta_1} \ln \left( - \frac{1}{2c} e^{(\psi(t, 2 \theta_1) - \psi( t,\theta_1))} + \frac{1}{2c}  \sqrt{e^{2(\psi(t,2  \theta_1) - \psi(t,\theta_1))} + 4ac e^{\psi(t,2 \theta_1)}} \right).
\]
By Corollary \ref{corollarly probability expression},
\[
\frac{1}{a} \mathbb{E} \left[Y_{\infty} \mathbbm{1}_{\{ \sigma^{\eta_{a}} \leq t\}} \; \big| \; X_{t} = x \right] +  \; \mathbb{P}( \sigma^{\eta_{a}}> t| \; X_{t} = x) =   \frac{1}{a} \left(  e^{ \theta_1 x - \psi(t, \theta_1)} + ce^{2  \theta_1 x- \psi(t,2\theta_1)} \right).
\]
By a similar argument as in Example \ref{example diract measure theta_1},  if for each $\theta>0$, $|\psi(t,\theta)| \to +\infty$ as $t \to +\infty$, we get that $Y_\infty=0$ a.s., and so by Corollary \ref{corollarly probability expression}, we get
\[
 \mathbb{P}\left( \sigma^{\eta_a} > t\;  |  \; X_{t} = x\right)= \frac{1}{a} \left(  e^{ \theta_1 x - \psi(t, \theta_1)} + ce^{2 \theta_1 x - \psi(t,2\theta_1)} \right).
\]
\end{example}
\section{Proof of Theorem \ref{thm asym PII martingale}} \label{section proof theorem 3.3}

\begin{proof}

\begin{enumerate}[label=(\roman*)]
\item We first prove \eqref{Theo3.4ia}. 
Let $\widetilde{\theta}>0$ and $\epsilon>0$ be chosen such that
\[
    \theta^*\leq\widetilde{\theta}
    <\widetilde{\theta}+\epsilon<2\theta_0,
    \qquad
    F([\widetilde{\theta},\widetilde{\theta}+\epsilon])>0.
\]
Such a choice is possible since $2\theta_0>\theta^*$.
For convenience, set
$I:=[\widetilde{\theta},\widetilde{\theta}+\epsilon]$.
Then
\begin{equation}
    \label{min martingale function PII}
    \begin{aligned}
    f(X_t,t)
    =\int_0^\infty
    e^{\theta X_t-\psi(t,\theta)}F(d\theta)
    \geq
    F(I)\exp\left\{
    \min_{\theta\in I}
    \left(\theta X_t-\psi(t,\theta)\right)
    \right\}.
    \end{aligned}
\end{equation}

Set
\[
    \gamma_t^{\theta_0}:=
    \begin{cases}
    \psi'_\theta(t,\theta_0),
    & L_\infty^{\theta_0}=+\infty,\\[4pt]
    B_t^{\theta_0},
    & L_\infty^{\theta_0}<+\infty.
    \end{cases}
\]
Since
\[
    \frac{\partial}{\partial\theta}
    \psi^{\theta_0}(t,\theta)\bigg|_{\theta=0}
    =\psi'_\theta(t,\theta_0),
\]
it follows directly from Theorem~\ref{thm SLLN for PII},
applied under $\mathbbm{P}^{\theta_0}$, that
\begin{equation}
    \label{eq SLLN under tilted measure leading term}
    \lim_{t\to\infty}
    \frac{X_t-\gamma_t^{\theta_0}}{A_t^{\theta_0}}
    =0,
    \qquad
    \mathbbm{P}^{\theta_0}\text{-a.s.}
\end{equation}
Furthermore, by \eqref{eq tilted characteristic triplet PII},
we have
\[
    \psi'_\theta(t,\theta_0)
    =B_t^{\theta_0}
    +\int_0^t\int_{-\infty}^{-1}
    xe^{\theta_0x}\Pi_s(dx)\,ds
    \leq B_t^{\theta_0}.
\]
Consequently, in either case, $\gamma_t^{\theta_0}
    \geq\psi'_\theta(t,\theta_0)$. 
Hence, for every $\theta\in I$, we obtain
\[
    \begin{aligned}
    \theta X_t-\psi(t,\theta)
    &=\theta\left(X_t-\gamma_t^{\theta_0}\right)
    +\theta\gamma_t^{\theta_0}-\psi(t,\theta)\\
    &\geq
    -(\widetilde{\theta}+\epsilon)
    \left|X_t-\gamma_t^{\theta_0}\right|
    +\theta\psi'_\theta(t,\theta_0)-\psi(t,\theta).
    \end{aligned}
\]
Taking the minimum over $\theta\in I$ yields
\begin{equation}
    \label{eq minimum exponent under tilted measure}
    \min_{\theta\in I}
    \left(\theta X_t-\psi(t,\theta)\right)
    \geq
    -(\widetilde{\theta}+\epsilon)
    \left|X_t-\gamma_t^{\theta_0}\right|+
    \min_{\theta\in I}
\left(\theta\psi'_\theta(t,\theta_0)-\psi(t,\theta)\right).
\end{equation}
In view of \eqref{eq SLLN under tilted measure leading term},
it therefore suffices to show that
\begin{equation}
    \label{eq positive liminf tilted exponent}
    \liminf_{t\to\infty}
    \min_{\theta\in I}
    \frac{\theta\psi'_\theta(t,\theta_0)-\psi(t,\theta)}
    {A_t^{\theta_0}}>0.
\end{equation}
Now, by the L\'evy--Khintchine representation, we have
\begin{equation}
    \label{eq exponent expression under tilted theta_0}
    \begin{aligned}
    \theta\psi'_\theta(t,\theta_0)-\psi(t,\theta)
    =
    \theta\left(\theta_0-\frac{\theta}{2}\right)C_t +
    \int_0^t\int_{-\infty}^0
    \left(\theta xe^{\theta_0x}-e^{\theta x}+1\right)
    \Pi_s(dx)\,ds.
    \end{aligned}
\end{equation}
We next establish a suitable lower bound for the small and
large jump components of
\eqref{eq exponent expression under tilted theta_0}.
For $\theta\in I$, define
\[
    H_\theta(y):=
    1-e^{-\theta y}-\theta ye^{-\theta_0y},
    \qquad y\geq0.
\]
Observe that $H_\theta(0)=0$ and
\[
    \begin{aligned}
    H'_\theta(y)
    =\theta e^{-\theta_0y}
    \left(e^{(\theta_0-\theta)y}-1+\theta_0y\right)
    \geq
    \theta(2\theta_0-\theta)ye^{-\theta_0y}
    \geq0,
    \end{aligned}
\]
where the first inequality follows from $e^z\geq1+z$,
for $z\in\mathbb{R}$, and the second follows from
$\theta<2\theta_0$.
Consequently, for $0\leq y\leq1$, we have
\[
    \begin{aligned}
    H_\theta(y)
    =\int_0^yH'_\theta(u)\,du
    \geq
    \theta(2\theta_0-\theta)e^{-\theta_0}
    \int_0^y u\,du
    =e^{-\theta_0}\theta
    \left(\theta_0-\frac{\theta}{2}\right)y^2.
    \end{aligned}
\]
On the other hand, since $H_\theta$ is nondecreasing,
for $y\geq1$, we obtain
\[
    H_\theta(y)\geq H_\theta(1)
    \geq e^{-\theta_0}\theta
    \left(\theta_0-\frac{\theta}{2}\right).
\]
Combining the above inequalities and taking $y=-x$, we obtain
\begin{equation}
    \label{eq lower bound tilted jump integrand}
    \theta xe^{\theta_0x}-e^{\theta x}+1
    \geq
    e^{-\theta_0}\theta
    \left(\theta_0-\frac{\theta}{2}\right)
    (1\wedge x^2),
    \qquad x<0.
\end{equation}
Substituting \eqref{eq lower bound tilted jump integrand}
into \eqref{eq exponent expression under tilted theta_0}
and using \eqref{eq comparison tilted characteristic mass},
we obtain
\[
    \begin{aligned}
    \theta\psi'_\theta(t,\theta_0)-\psi(t,\theta)
    &\geq
    e^{-\theta_0}\theta
    \left(\theta_0-\frac{\theta}{2}\right)
    \left(C_t+\widetilde{M}_t+L_t\right)
    \geq
    e^{-\theta_0}\theta
    \left(\theta_0-\frac{\theta}{2}\right)
    S_t^{\theta_0}.
    \end{aligned}
\]
Since $I$ is a compact subinterval of $(0,2\theta_0)$,
we have
\[
    c_I:=e^{-\theta_0}
    \min_{\theta\in I}
    \theta\left(\theta_0-\frac{\theta}{2}\right)>0.
\]
It follows that
\begin{equation}
    \label{eq lower bound deterministic tilted exponent}
    \min_{\theta\in I}
    \left(\theta\psi'_\theta(t,\theta_0)-\psi(t,\theta)\right)
    \geq c_I S_t^{\theta_0}.
\end{equation}
As $A^{\theta_0}$ is a leading term of
$\Lambda^{\theta_0}$, we have
\[
    \frac{S_t^{\theta_0}}{A_t^{\theta_0}}
    \dto\kappa^{\theta_0}\in[1,\infty).
\]
Consequently,
\[
    \begin{aligned}
    \liminf_{t\to\infty}
    \min_{\theta\in I}
    \frac{\theta\psi'_\theta(t,\theta_0)-\psi(t,\theta)}
    {A_t^{\theta_0}}
    \geq
    c_I\kappa^{\theta_0}>0,
    \end{aligned}
\]
establishing \eqref{eq positive liminf tilted exponent}. Finally, combining
\eqref{eq SLLN under tilted measure leading term},
\eqref{eq minimum exponent under tilted measure} and
\eqref{eq lower bound deterministic tilted exponent}, we obtain
\[
    \liminf_{t\to\infty}
    \min_{\theta\in I}
    \frac{\theta X_t-\psi(t,\theta)}{A_t^{\theta_0}}
    \geq c_I\kappa^{\theta_0}>0,
    \qquad
    \mathbbm{P}^{\theta_0}\text{-a.s.}
\]
Since $A_t^{\theta_0}\to+\infty$, it follows that
\[
    \min_{\theta\in I}
    \left(\theta X_t-\psi(t,\theta)\right)
    \dto+\infty,
    \qquad
    \mathbbm{P}^{\theta_0}\text{-a.s.}
\]
Then, \eqref{Theo3.4ia} follows from
\eqref{min martingale function PII}. To prove \eqref{PII martingale main convergence equation}, we directly show that
\begin{equation*} 
   \mathbb{P}\left( \sigma^{\eta_a} > t_0 \; \; | \; \; X_{t_0} = x_0\right) =   \frac{f(x_0, t_0)}{a},
\end{equation*}
which from Theorem \ref{thm dynkin type BVP} implies $\mathbb{E} \left[Y_{\infty} \mathbbm{1}_{\{ \sigma^{\eta_a} \leq t_0\}} \; \big| \; X_t = x_0 \right]=0$. Due to non-negativity of the random variable $Y_\infty$, we conclude that $Y_\infty=0$ a.s.  
Let $\theta>0$. Using (\ref{esscher transfrom PII}), we define the following normalised tilted measure with respect to the measure $F$
\[
F_{x_0, t_0} (d \theta) :=   \frac{d \mathbbm{P}_{(0,0)}^{\theta}}{d \mathbbm{P}_{(0,0)}} (x_0) \bigg|_{\mathcal{F}_{t_0}} F(d \theta) \bigg/ \left[ \int_{0}^{\infty}  \frac{d \mathbbm{P}_{(0,0)}^{\theta}}{d \mathbbm{P}_{(0,0)}} (x_0) \bigg|_{\mathcal{F}_{t_0}} F(d \theta) \right].
\]
Now, we can define the following mixing probability measure 
\[
\mathbbm{Q}_{(x_0, t_0)}(\cdot) = \int_{0}^{\infty} \mathbbm{P}_{(x_0,t_0)}^{\theta} (\cdot) F_{x_0, t_0} (d \theta).
\] 
Then, on $\mathcal{F}_{t}^{t_0}$ with $t>t_0$, $\mathbbm{Q}_{(x_0, t_0)}$ and $\mathbbm{P}_{(x_0,t_0)}$ are mutually absolutely continuous with respect to each other, with the Radon-Nikodym derivative given by 
\begin{eqnarray*}
      L_t  =  \frac{d \mathbbm{Q}_{(x_0, t_0)}}{d \mathbbm{P}_{(x_0,t_0)}}\bigg|_{\mathcal{F}_{t}} 
      & = & \int_{0}^{\infty}  \frac{d \mathbbm{P}^{\theta}_{(x_0,t_0)}}{d \mathbbm{P}^{0}_{(x_0,t_0)}} \bigg|_{\mathcal{F}_{t}}F_{x_0, t_0} (d \theta)  = \frac{f(X_t, t)}{f(x_0, t_0)},
\end{eqnarray*}
which is a martingale. By the optional stopping theorem,
\begin{eqnarray*}
     \mathbbm{P}_{(x_0,t_0)} (t_0 \leq T_{0}^{\eta_{a}} \leq t_1) &=  \int_{\{t_0 \leq T_{0}^{\eta_{a}} \leq t_1 \}} L_{t_1}^{-1} d\mathbbm{Q}_{x_0, t_0} 
     =  \int_{\{t_0 \leq T_{0}^{\eta_{a}} \leq t_1 \}}  \frac{f(x_0, t_0)}{f(X_{T_{0}^{\eta_{a}}}, T_{0}^{\eta_{a}})}d\mathbbm{Q}_{x_0, t_0}.
\end{eqnarray*}
Hence, we get
\[
    \mathbbm{P}_{(x_0,t_0)} (t_0 \leq  T_{0}^{\eta_{a}}  \leq t_1) = a^{-1} f(x_0, t_0) \mathbbm{Q}_{(x_0, t_0)} (t_0 \leq  T_{0}^{\eta_{a}} \leq t_1 ).
\]
 Now, the task is to show that $\lim\limits_{t_1 \to \infty}  \mathbbm{Q}_{x_0, t_0} (t_0 \leq  T_{0}^{\eta_{a}} \leq t_1 ) = 1$, which is the case if 
\begin{equation} \label{tilted process prob PII}\mathbbm{P}^{\theta_0}_{(x_0,t_0)} (t_0 \leq  T_{0}^{\eta_{a}} < \infty) = 1
\end{equation}
for all $\theta_0 \geq \theta^*$. By (i),  $f(X_t,t)$ goes to infinity under $\mathbbm{P}^{\theta_0}$ for all $\theta_0 > \theta^*/2 $, which implies \eqref{tilted process prob PII}.
\item 
Since $A$ is a leading term of $\Lambda$, the assumption
$A_\infty<+\infty$ implies that $C_\infty<+\infty,
\widetilde{M}_\infty<+\infty,
L_\infty<+\infty.$
Consequently, both the continuous martingale
and the compensated small-jump components of $X$ converge
almost surely to finite random variables, see Theorem 1 and Theorem 5 of Chapter 6 of \cite{liptser2012theory}.
Furthermore, since $L_\infty<+\infty$, only finitely many
large jumps occur almost surely.
Hence, there exists a finite random variable $Y_\infty$
such that
\[
    X_t-B_t\dto Y_\infty,
    \qquad\mathbbm{P}\text{-a.s.}
\]
Let $\widetilde{\psi}(t,\theta)$ denote the Laplace exponent
of $X_t-B_t$, i.e. $   \widetilde{\psi}(t,\theta)
    :=\psi(t,\theta)-\theta B_t$. 
By the inequalities $\theta^2x^2e^{-\theta}/2
    \leq e^{\theta x}-1-\theta x
    \leq{\theta^2x^2}/{2}$ for $-1<x<0$ 
and $1-e^{-\theta}\leq1-e^{\theta x}\leq1$ for $x\leq-1$, which hold for every $\theta>0$, it follows from the
L\'evy--Khintchine representation that
\begin{equation*}
    \begin{aligned}
    &\frac{\theta^2}{2}
    \left(C_t+e^{-\theta}\widetilde{M}_t\right)-L_t
    \leq \widetilde{\psi}(t,\theta)
    \leq
    \frac{\theta^2}{2}
    \left(C_t+\widetilde{M}_t\right)
    -(1-e^{-\theta})L_t.
    \end{aligned}
\end{equation*}
Moreover, the above inequalities yield
\[
    \begin{aligned}
    &\int_0^\infty\int_{-\infty}^{0}
    \left|e^{\theta x}-1
    -\theta x\mathbbm{1}_{\{x>-1\}}\right|
    \Pi_s(dx)\,ds
    \leq
    \frac{\theta^2}{2}\widetilde{M}_\infty
    +L_\infty<+\infty.
    \end{aligned}
\]
Consequently, since $C_\infty<+\infty$, it follows
by the dominated convergence theorem that, for every
$\theta>0$,
\[
    \widetilde{\psi}(t,\theta)
    \dto\widetilde{\psi}(\infty,\theta)\in\mathbb{R}.
\]
Finally, since $(f(X_t,t))_{t\geq0}$ is a nonnegative
martingale under $\mathbbm{P}$, it converges almost surely
to a finite random variable, which is strictly positive by Fatou's lemma.
\end{enumerate}
\end{proof}

\section{Spectrally negative L\'evy processes} \label{section sepctrally negative levy}

By choosing the semimartingale triplets to be linear in time, i.e.,
\[
    B_t = \mu t, \quad C_t = \sigma^2 t, \quad \nu(dt,dx) = dt \Pi(dx),
\]
where $\mu, \sigma \in \mathbb{R}$ and $\Pi = (\Pi(A))_{ A \in \mathcal{B}(\mathbb{R}^{-})}$ is a positive measure on $\mathbb{R}^-$ with the usual conditions and $\mathcal{B}(\mathbb{R}^{-})$ the Borel sigma algebra on $\mathbb{R}^-$, we get a spectrally negative process with stationary and independent increments,  known as a spectrally negative L\'evy process with L\'evy triplet $(\mu, \sigma^2, \Pi)$, see Corollary II.4.19 of \cite{jacod2002limit}. We additionally assume that this process is not the negative of a subordinator. 
 Due to L\'evy–It\^o path decomposition, we can decompose $X$ as
\begin{equation} \label{levy ito decomposition}
    X_t = \mu t + \sigma W_t + M_t + J_t ,
\end{equation}
where $W, J$ and $M$ are independent  L\'evy processes. $W$ is a standard BM, $J$ is a compound Poisson process with jumps of absolute size larger or equal than one, and $M$ is a pure jump square-integrable martingale with an almost surely countable number of path discontinuities (or jumps) on each finite time interval, which are of size less than one.
Throughout here, we use the notations $ \mathbb{P}^{\mu}_{(x_0, t_0)}$ and $\mathbb{E}^{\mu}_{(x_0,t_0)}$ to respectively denote the probability law and the expectation with respect to it law of the process starting from $x_0$ at time $t_0$ with drift coefficient $\mu$. We set $ \mathbb{P}^{0}_{(0, 0)} := \mathbb{P}$ for convenience. The Laplace exponent in this case is $\psi(t, \theta) = t \psi(\theta)$ where $\psi: [0,\infty) \to \mathbb{R}$ is the L\'evy-Khintchine exponent
\begin{equation} \label{Levy-khintchine form for Levy process}
    \psi(\theta) = \mu \theta + \frac{1}{2} \sigma^2 \theta^2 + \int_{-\infty}^{0} (e^{\theta x} - 1 - \theta x \mathbbm{1}_{\{x>-1\}}) \Pi(dx).
\end{equation}
In particular, we have
\begin{equation} \label{mean of X expression}
    \mathbb{E}[X_1] = \psi'(0^+) = \mu + \int_{-\infty}^{-1}  x  \Pi(dx) \; \in [- \infty, +\infty),
\end{equation}
and the process drifts to infinity if and only if
$\psi'(0^+)>0$, oscillates if and only if $\psi'(0^+)=0$ and drifts to minus infinity if
and only if $\psi'(0^+)<0$, see Theorem 7.2 of \cite{kyprianou2014fluctuations}. The right inverse of $\psi$ is now defined by
\begin{equation} \label{equation levy laplace inverse Phi(q)}
     \Phi(q) = \sup \{\lambda \geq 0 ; \psi(\lambda) = q\}.
\end{equation}
 If $\psi'(0^+) \geq 0$, then $\theta = 0$ is the unique solution to $\psi(\theta) = 0$ on $[0,\infty)$. Otherwise, there are two solutions, 
0 and $\theta=\Phi(0)>0$, see e.g. Chapter 8 of \cite{kyprianou2014fluctuations}. Hence, due to strict convexity of $\psi$, we get the following relations
\begin{enumerate}[label=(\alph*)]
 \item \makebox[\linewidth]{\(\begin{aligned}[t]
          \mathbb{P}\left(\limsup\limits_{t \to \infty}{X_t} = +\infty \right) =1 \; \; \; \Leftrightarrow \; \; \;  \psi'(0^{+}) \geq 0 \; \; \; \Leftrightarrow \; \; \; \psi(\theta) > 0 \; \; \forall \; \theta>0,
        \end{aligned}\)} 
 \item \makebox[\linewidth]{\(\begin{aligned}[t]
          \mathbb{P}\left(\lim\limits_{t \to \infty}{X_t} = -\infty \right) =1 \; \; \; \Leftrightarrow \; \; \; \psi'(0^{+}) < 0 \; \; \; \Leftrightarrow \begin{cases}
 \psi(\theta) \leq 0 \; \; & \text{for} \; \theta \in [0, \Phi(0)],\; \; \\   
 \psi(\theta) > 0  & \text{for}\; \; \;  \theta > \Phi(0).\\   
\end{cases}
        \end{aligned}\)} 
\end{enumerate}
We refer to such processes, as processes of type (a) or type (b), with an abuse of notation. It is also well-known that for $c>0$ and $t > t_0$, under the following exponential change of measure, also known as \textit{Esscher transform} 
\begin{equation} \label{esscher transfrom Levy}
        d \mathbbm{P}^{c}_{(x_0,t_0)} |_{\mathcal{F}_t} = e^{c (X_t - x_0) - \psi(c)(t-t_0)} d \mathbbm{P}_{(x_0,t_0)} |_{\mathcal{F}_t} ,
\end{equation}
we get a spectrally negative L\'evy processes with Laplace exponent $\psi_{c}(\theta) = \psi(\theta+c) - \psi(c)$ for $\theta > -c$, see Theorem 3.9  of \cite{kyprianou2014fluctuations}.
If $X$ is of type (a), we have $\mathbb{E}[X_1]$ in \eqref{mean of X expression} is non-negative, and together with the non-negativity of the L\'evy measure implies that $\mu \geq  - \int_{-\infty}^{-1}  x  \Pi(dx) \geq 0$. So whenever $\mu$ is 0, $X$ is necessarily of oscillating type. Moreover, we can update the results of Proposition \ref{lemma boundary properties PII} to the L\'evy case.
\begin{corollary}
   The boundaries $\eta_a$ for spectrally-negative L\'evy processes satisfy the following properties:
\begin{enumerate} [label=(\roman*)]
    \item are infinitely continuously differentiable;
    \item are monotone increasing if $X$ is of type (a);
    \item are concave;
    \item  satisfy this property: $\lim\limits_{t \to \infty} \eta_{a}(t)/t = \lim\limits_{\theta\to\theta^*}\psi(\theta)/\theta$, 
    where equality is understood in the extended sense, allowing both limits to be negative infinity.
\end{enumerate}
\end{corollary}
\noindent 
As mentioned in Remark \ref{remark PII to exponential Levy convergence}, $f(X_t,t)$ converges to 0 almost surely without the need of having conditions  (i) or (ii) of Theorem \ref{thm SLLN for PII} on the big jumps. We can then use Corollary \ref{corollary PII LPT expression with limit being 0} to construct a few examples. 
\begin{example}
    Consider $F(d \theta) = \delta_{\theta_1}$ for $\theta_1 >0$. Then,  for $a>1$,
    \[
 \int_{0}^{\infty} e^{\eta_a(t) \theta - \psi(\theta)t} F(d \theta) = a \; \; \; \Leftrightarrow \; \; \; \eta_a(t) = \frac{\psi(\theta_1)}{\theta_1}t + \frac{\ln{a}}{\theta_1}.
    \]
By Theorem \ref{thm dynkin type BVP},
\[
 \mathbb{P}\left( \sigma^{\eta_a} > 0 \; \; | \; \; X_{0} = 0\right) =  \mathbb{P}\left(T_0^{\eta_a} < \infty \; \; | \; \; X_{0} = 0\right) = \frac{f(0, 0)}{a} = e^{-\theta_1 b},
\]
where $b= \ln{a}/\theta_1$. This result can also be obtained by using results from FPTs of L\'evy processes to constant boundaries. By fluctuation theory for spectrally negative L\'evy process, see Theorem 3.12 of \cite{kyprianou2014fluctuations}, 
\begin{equation} \label{spec levy hitting barrier laplace}
    \mathbb{E}\left[e^{-q T_0^x} \mathbbm{1}_{\{T_0^x < \infty \} }\right] = e^{- \Phi(q)x},
\end{equation}
where $x$ is any positive level. By letting $q \to 0$, we get
\begin{equation} \label{spec levy hitting barrier finite}
    \mathbb{P}(T_0^x < \infty) = e^{- \Phi(0)x}.
\end{equation}
We can then relate the FPT of $X$ hitting $\eta_a$ to another spectrally negative L\'evy process with a different drift hitting level $b$, 
\[
T^{\eta_a}_0 = \inf \left\{t > 0; X_t \geq \frac{\psi(\theta_1)}{\theta_1}t + b \right\} = \inf \left\{t > 0;  \Tilde{X}_t  \geq  b \right\},
\]
where $\Tilde{X}_t = X_t - \frac{\psi(\theta_1)}{\theta_1}t$ with its Laplace exponent $\Tilde{\psi}(\theta) = \psi(\lambda) - \lambda \frac{\psi(\theta_1)}{\theta_1}$. Then
\[
   \tilde{\Phi}(0) =  
   \sup \left\{\lambda \geq 0; \psi(\lambda) = \lambda \frac{\psi(\theta_1)}{\theta_1} \right\} = \theta_1,
\]
and by (\ref{spec levy hitting barrier finite}), we get the result.
\end{example}
\begin{example}\label{Example6.2} Here, we focus on spectrally negative L\'evy processes with phase-type (PH) jumps. PH distributions arise as the distribution of absorption times of finite-state continuous-time Markov chains, form a dense class in the set of probability distributions on $(0,\infty)$, and are closed under convolution. These properties make them particularly useful in applications such as queueing theory, risk theory, and, more recently, L\'evy process modelling  \cite{AliliKyprianou2005some,Asmussen1996}. Concretely, let $(Y_t)_{t \geq 0}$ be a Markov jump process on a finite state space $\{1,\dots,m\}$ with an additional absorbing state $\Delta$. Its initial distribution is given by a simplex $\boldsymbol{\alpha} = [\alpha_1,...,\alpha_m]$ such that $ \alpha_i = \mathbb{P} ({Y_0 = i})$ for
every $i = 1, . . . , m$. The intensity matrix $\mathbf{Q}$, partitioned into the $m$ transient states and the absorbing state $\Delta$, is given by
\[\mathbf{Q}=
\begin{bmatrix}
\mathbf{T} &  \mathbf{t}\\
\mathbf{0} & 0 
\end{bmatrix}
\]
where $\mathbf{T} \in \mathbb{R}^{m \times m}$ is the sub-generator of the transient states, and $\mathbf{t} := - \mathbf{T} \mathbf{1}$ where $\mathbf{1} = [1,...1]'$. It is known
that $\mathbf{T}$ is non-singular and thus invertible, see \cite{EGAMI2014}. The absorption time
\[
J := \inf\{s \geq 0 : Y_s = \Delta\}
\]
is said to have a PH distribution, written $J \sim \mathrm{PH}(m, \boldsymbol{\alpha},\mathbf{T})$. The density of $J$ is given by
\[
f_J(y) = \boldsymbol{\alpha} e^{\mathbf{T} y} \mathbf{t}, \qquad y > 0,
\]
where $e^{\mathbf{T} y}$ is a matrix exponential.

A natural way to incorporate PH structure into L\'evy processes is to consider compound Poisson processes with PH jump sizes. This leads to a class of spectrally negative L\'evy processes that retains a high degree of analytical tractability. Let $(W_t)_{t \geq 0}$ be a standard BM, and let $(N_t)_{t \geq 0}$ be a Poisson process with intensity $\lambda > 0$, independent of $W$. Let $(J_k)_{k \geq 1}$ be an i.i.d.\ sequence of PH random variables with distribution $\mathrm{PH}(m, \boldsymbol{\alpha},\mathbf{T})$, independent of $W$ and $N$. We define the process
\[
X_t = \sigma W_t - \sum_{k=1}^{N_t} J_k, \qquad t \geq 0,
\]
where $\sigma > 0$. Then $(X_t)_{t \geq 0}$ is a spectrally negative L\'evy process with finite activity jumps. The Laplace exponent $\psi$ of $X$ is given by
\[
\psi(\theta)
=
\frac{\sigma^2}{2}\theta^2
+
\lambda \left( \boldsymbol{\alpha} (\theta I - \mathbf{T})^{-1} \mathbf{t} - 1 \right).
\]
This representation shows that the Laplace exponent is expressed in terms of a matrix resolvent, and is therefore rational in $\theta$. The transition density $p_t(x)$ of $X$ can be written using the Poisson mixture representation. Conditioning on the number of jumps, we get
\[
p_t(x)
= \sum_{n=0}^{\infty} \mathbb{P}(N_t = n) f_{X_t | N_t=n} (x) =
e^{-\lambda t} \sum_{n=0}^{\infty} \frac{(\lambda t)^n}{n!} g_n(x),
\]
where
\[
g_0(x) = \phi_{\nu}(x)
=
\frac{1}{\sqrt{2\pi \nu}} \exp\!\left(-\frac{x^2}{2\nu}\right), \quad \nu = \sigma^2 t,
\]
and for $n \geq 1$,
\[
g_n(x)
=
\int_0^\infty \phi_{\nu}(x+y)\, f_{S_n}(y)\, dy,
\]
with
\[
S_n = J_1 + \cdots + J_n.
\]
Since  PH distributions are closed under convolution, $S_n$ is again phase-type, with representation
\[
f_{S_n}(y) = \boldsymbol{\alpha_n} e^{\mathbf{T_n} y} \mathbf{t_n}, \qquad y > 0,
\]
for suitable $(\boldsymbol{\alpha_n}, \mathbf{T_n})$. Thus, 
using convolutions gives
\[
p_t(x)
 = 
e^{-\lambda t} \phi_{\nu}(x)
+
e^{-\lambda t} \sum_{n=1}^{\infty} \frac{(\lambda t)^n}{n!}
\int_0^\infty \phi_{\nu}(x+y)\, \boldsymbol{\alpha_n} e^{\mathbf{T_n} y} \mathbf{t_n} \, dy.
\]
Going back to the mixture of exponential martingales, using \eqref{v function tail of LPT main result}, we get
\[
    a \mathbb{P}( \sigma^{\eta_a} \leq t) = 
    a\int_{- \infty}^{\eta_a(t)} p_t(x)dx-
    \int_{- \infty}^{\eta_a(t)} \int_{0}^{\infty}  e^{\theta x - t\psi( \theta)} p_t(x)  F(d \theta) dx,    
\]
with $p_t(x)$ as given above.
\end{example}
\begin{example}
Consider the spectrally negative L\'evy process
\[
X_t = \sigma W_t - \sum_{k=1}^{N_t} J_k, \qquad t \geq 0,
\]
where $(W_t)$ is a standard BM, $(N_t)$ is a Poisson process with rate $\lambda > 0$, and $J_k$ are i.i.d exponential distributed random variables with rate $\eta>0$, i.e. $J_k \sim \mathrm{Exp}(\eta)$. The Laplace exponent of $X$ is
\[
\psi(\theta)
=
\frac{\sigma^2}{2}\theta^2
+
\lambda\left(\frac{\eta}{\theta + \eta} - 1\right), \qquad \theta \geq 0.
\]
The transition density admits the Poisson-mixture representation
\[
p_t(x)
=
e^{-\lambda t}\,\varphi_v(x)
+
e^{-\lambda t}\sum_{n=1}^{\infty}
\frac{(\lambda t)^n}{n!}\,
I_n(x; \eta)
\]
where for $n \geq 1$,
\[
I_n(x ; \eta)
=
\int_0^\infty
\varphi_v(x+u)
\frac{\eta^n}{(n-1)!}
u^{n-1}e^{-\eta u}\,du .
\]
Comparing with Example \ref{Example6.2}, this corresponds to a specific phase-type distribution with only a single transient state $(m=1)$, where $\boldsymbol{\alpha}  = (1)$, $ \mathbf{T} = (-\eta), \mathbf{t} = \eta$ and $J\sim \textrm{Exp}(\eta)$. 
Now, using formula 3.462.1 of \cite{gradshteyn2007table} 
with $\nu = n, 
\beta = 1/(2v)$ and $
\gamma = \eta + x/v$, we obtain 
\[
I_n(x ; \eta)
=
\frac{\eta^n\,v^{\frac n2-\frac12}}{\sqrt{2\pi}}\;
\exp\!\left(
\frac{\eta^2 v}{4}
+
\frac{\eta x}{2}
-
\frac{x^2}{4v}
\right)
D_{-n}\!\left(
\big(\eta+\tfrac{x}{v}\big)\sqrt v
\right),
\]
where $D_{-n}$ denotes the parabolic cylinder function. Here,
\[
D_{-n}(x)=\frac{e^{-\frac{x^2}{4}}}{(n-1)!}\int_0^{\infty} t^{n-1}e^{-\frac{t^2}{2}-xt} dt.
\]
In particular, using 
\[
D_{-1}(x)
=
\sqrt{2\pi}\,e^{x^{2}/4}\Phi(-x).
\]
we obtain  
\[
I_1(x;\eta)
=
\eta\,\exp\left(\frac{\eta^2 v}{2}+\eta x\right)
\Phi\left(-\frac{x+\eta v}{\sqrt{v}}\right),
\]
where $\Phi$ denotes the standard normal distribution function. 

Assuming that we have the above model for our process with the mixture of exponential martingales $f$, then, by \eqref{v function tail of LPT main result}, we get
\[
\begin{aligned}
    a \mathbb{P}( \sigma^f \leq t)  
    & =  a \int_{- \infty}^{\eta_a(t)}  \left( e^{-\lambda t}\,\varphi_v(x)
+ e^{-\lambda t}\sum_{n=1}^{\infty} \frac{(\lambda t)^n}{n!} I_n(x; \eta) \right) dx \\
& -  \int_{- \infty}^{\eta_a(t)} \int_{0}^{\infty}  e^{\theta x - t\psi( \theta)} \left( e^{-\lambda t}\,\varphi_v(x)
+ e^{-\lambda t}\sum_{n=1}^{\infty} \frac{(\lambda t)^n}{n!} I_n(x; \eta) \right)  F(d \theta) dx.
\end{aligned}
\]
For the special case of $F(d \theta) = \delta_{\theta_1}$ for $\theta_1 >0$, which corresponds to the boundary being a straight line with a slope $\eta_a(t) = \frac{\psi(\theta_1)}{\theta_1}t + \frac{\ln{a}}{\theta_1}$, we get the following simplified expression for the distribution function of the LPT
\[
\begin{aligned}
    &a \mathbb{P}( \sigma^f \leq t)  
     =  a \int_{- \infty}^{\eta_a(t)}  e^{-\lambda t}\, \left( \varphi_v(x)
+ \sum_{n=1}^{\infty} \frac{(\lambda t)^n}{n!} I_n(x; \eta) \right) dx \\
& -  \int_{- \infty}^{\eta_a(t)} e^{-\lambda t\,\frac{\eta}{\eta+\theta_1}}
\left(
\varphi_v(x-v\theta_1)
+
\sum_{n=1}^{\infty}
\frac{\left(\lambda t\,\frac{\eta}{\eta+\theta_1}\right)^n}{n!}\,
I_n(x-v\theta;\eta+\theta_1)
\right) dx \\
& = a e^{-\lambda t}
\left[
\Phi\!\left(\frac{\eta_a(t)}{\sqrt v}\right)
+
\sum_{n=1}^\infty
\frac{(\lambda t)^n}{n!}
\int_0^\infty
\Phi\!\left(\frac{\eta_a(t)+u}{\sqrt v}\right)
\frac{\eta^n}{(n-1)!}u^{n-1}e^{-\eta u}\,du
\right] \\
& - e^{-\lambda t \frac{\eta}{\eta+\theta_1}}
\left[
\Phi\!\left(\frac{\eta_a(t)-v\theta_1}{\sqrt v}\right)
+
\sum_{n=1}^{\infty}
\frac{\left(\lambda t \frac{\eta}{\eta+\theta_1} \right)^n}{n!}
\int_0^\infty
\Phi\!\left(\frac{\eta_a(t)-v\theta_1+u}{\sqrt v}\right)
\frac{(\eta+\theta_1)^n}{(n-1)!}u^{n-1}e^{-(\eta+\theta_1) u}\,du
\right].
\end{aligned}
\]
\end{example}
\subsection*{Declaration}The majority of this paper was written while A. Ahari was member of the Department of Statistics at the University of Warwick, following some initial work from his PhD thesis \cite{Ariathesis2024}. The present manuscript considers a more general setting and includes additional results such as the SLLN. 
A. Ahari was funded by EPSRC grant [EP/V520226/1] as part of the Warwick CDT in Mathematics and Statistics.


\begin{thebibliography}{10}

\bibitem{Ariathesis2024}
A.~Ahari.
\newblock {\em Boundary crossing problems for one-dimensional Markov processes
  to moving boundaries}.
\newblock {P}h{D} thesis, University of Warwick, 2024.

\bibitem{AliliKyprianou2005some}
L.~Alili and A.~E. Kyprianou.
\newblock {S}ome remarks on first passage of {L}évy processes, the {A}merican
  put and pasting principles.
\newblock {\em The Annals of Applied Probability}, 15(3):2062--2080, 2005.

\bibitem{Appell1892surlequation}
P.~Appell.
\newblock Sur l’équation $\frac{\partial^{2}z}{\partial
  x^{2}}-\frac{\partial z}{\partial y}=0$ et la théorie de la chaleur.
\newblock {\em Journal de Mathématiques Pures et Appliquées}, 8:187--216,
  1892.

\bibitem{Asmussen1996}
S.~Asmussen, O.~Nerman, and M.~Olsson.
\newblock Fitting phase-type distributions via the em algorithm.
\newblock {\em Scandinavian Journal of Statistics}, 23:419--441, 1996.

\bibitem{Krammsavov2015firstpassage}
F.~Aurzada, T.~Kramm, and M.~Savov.
\newblock First passage times of {L}\'evy processes over a one-sided moving
  boundary.
\newblock {\em Markov Processes and Related Fields}, 21(1):1--38, 2015.

\bibitem{aylwin2017thesis}
A.~Aylwin.
\newblock {\em Self-similar {M}arkov processes and the time inversion
  property.}
\newblock {P}h{D} thesis, University of Warwick, 2017.

\bibitem{bertoin1996levy}
J.~Bertoin.
\newblock L{\'e}vy processes.
\newblock {\em Cambridge University Press}, 1996.

\bibitem{cheridito2012processes}
P.~Cheridito, A.~Nikeghbali, and E.~Platen.
\newblock Processes of class sigma, last passage times, and drawdowns.
\newblock {\em SIAM Journal on Financial Mathematics}, 3(1):280--303, 2012.

\bibitem{EGAMI2014}
M.~Egami and K.~Yamazaki.
\newblock Phase-type fitting of scale functions for spectrally negative {L}évy
  processes.
\newblock {\em Journal of Computational and Applied Mathematics}, 264:1--22,
  2014.

\bibitem{friedman2008partial}
A.~Friedman.
\newblock {\em Partial differential equations of parabolic type}.
\newblock Courier Dover Publications, 2008.

\bibitem{gallardo2005some}
L.~Gallardo and M.~Yor.
\newblock Some new examples of {M}arkov processes which enjoy the
  time-inversion property.
\newblock {\em Probability theory and related fields}, 132:150--162, 2005.

\bibitem{gradshteyn2007table}
I.~S. Gradshteyn and I.M. Ryzhik.
\newblock {\em Table of integrals, series, and products}.
\newblock Elsevier, 2007.

\bibitem{jacod2002limit}
J.~Jacod and A.~Shiryaev.
\newblock {\em Limit Theorems for Stochastic Processes}.
\newblock Grundlehren der mathematischen Wissenschaften. Springer Berlin
  Heidelberg, 2002.

\bibitem{Yorblancmethodforfinance2009}
M.~Jeanblanc, M.~Yor, and M.~Chesney.
\newblock {\em Mathematical methods for financial markets}.
\newblock Springer London, London, 2009.

\bibitem{KabanovLipsterShiryaev1979}
J.~M. Kabanov, R.~S. Liptser, and A.~N. Shiryaev.
\newblock Absolute continuity and singularity of locally absolutely continuous
  probability distributions. i.
\newblock {\em Mathematics of the USSR-Sbornik}, 35(5):631, 1979.

\bibitem{Kaji2017}
S.~Kaji.
\newblock First passage problems over increasing boundaries for {L}évy
  processes with exponentially decayed {L}évy measures.
\newblock {\em Theory of Probability \& Its Applications}, 61(1):140--151,
  2017.

\bibitem{karatzas1991brownian}
I.~Karatzas and S.~Shreve.
\newblock {\em Brownian Motion and Stochastic Calculus}.
\newblock Graduate Texts in Mathematics (113) (Book 113). Springer New York,
  1991.

\bibitem{kolokoltsov2011levy}
V.N. Kolokoltsov.
\newblock The {L}{\'e}vy--khintchine type operators with variable {L}ipschitz
  continuous coefficients generate linear or nonlinear {M}arkov processes and
  semigroups.
\newblock {\em Probability theory and related fields}, 151(1):95--123, 2011.

\bibitem{kolokoltsov2011stochastic}
V.N. Kolokoltsov.
\newblock Stochastic integrals and {SDE} driven by nonlinear {L}{\'e}vy noise.
\newblock {\em Stochastic Analysis 2010}, pages 227--242, 2011.

\bibitem{kyprianou2014fluctuations}
A.E. Kyprianou.
\newblock {\em Fluctuations of L{\'e}vy Processes with Applications:
  Introductory Lectures}.
\newblock Springer Berlin Heidelberg, 2014.

\bibitem{lai1974martingales}
T.~L. Lai.
\newblock Martingales and boundary crossing probabilities for {M}arkov
  processes.
\newblock {\em The Annals of Probability}, 2(6):1152--1167, 1974.

\bibitem{lawi2008towards}
S.~Lawi.
\newblock Towards a characterization of {M}arkov processes enjoying the
  time-inversion property.
\newblock {\em Journal of Theoretical Probability}, 21:144--168, 2008.

\bibitem{lerche1986boundary}
H.R. Lerche.
\newblock {\em Boundary Crossing of Brownian Motion: Its Relation to the Law of
  the Iterated Logarithm and to Sequential Analysis}.
\newblock Lecture notes in statistics. Springer New York, NY, New York, 1986.

\bibitem{liptser2012theory}
R.~Liptser and A.N. Shiryayev.
\newblock {\em Theory of Martingales}.
\newblock Mathematics and its Applications. Springer Netherlands, 1989.

\bibitem{Liptser1980}
R.~S.~H. Liptser.
\newblock A strong law of large numbers for local martingales.
\newblock {\em Stochastics}, 3(1-4):217--228, 1980.

\bibitem{madan2008blackscholes}
D.~Madan, B.~Roynette, and M.~Yor.
\newblock From {B}lack-{S}choles formula, to local times and last passage times
  for certain submartingales.
\newblock {\em HAL}, 2008(0), 2008.

\bibitem{neveu1975discrete}
J.~Neveu and T.P. Speed.
\newblock {\em Discrete-parameter martingales}.
\newblock North-Holland, 1975.

\bibitem{nikeghbali2008onhonest}
A.~Nikeghbali and E.~Platen.
\newblock On honest times in financial modeling.
\newblock Research Paper Series 229, Quantitative Finance Research Centre,
  University of Technology, Sydney, 2008.

\bibitem{NikeghPlatenLPTSurvey}
A.~Nikeghbali and E.~Platen.
\newblock A reading guide for last passage times with financial applications in
  view.
\newblock {\em Finance and Stochastics}, 17(3):615--640, July 2013.

\bibitem{NikeghbaliYor2006doobsmaximal}
A.~Nikeghbali and M.~Yor.
\newblock Doob's maximal identity, multiplicative decompositions and
  enlargements of filtrations.
\newblock {\em Illinois Journal of Mathematics.}, 50(1-4):791 -- 814, 2006.

\bibitem{novikov1981martingale}
A.~A. Novikov.
\newblock The martingale approach in problems on the time of the first crossing
  of nonlinear boundaries.
\newblock {\em Trudy Matematicheskogo Instituta imeni VA Steklova.},
  158:130--152, 1981.

\bibitem{profetayor2010option}
C.~Profeta, B.~Roynette, and M.~Yor.
\newblock {\em Option prices as probabilities}.
\newblock Springer, 2010.

\bibitem{Redner2001Guide}
S.~Redner.
\newblock {\em A Guide to First-Passage Processes}.
\newblock Cambridge University Press, 2001.

\bibitem{revuzyor1999continuous}
D.~Revuz and M.~Yor.
\newblock {\em Continuous martingales and Brownian motion}, volume 293.
\newblock Springer-Verlag, Berlin, Berlin, 3rd edition, 1999.

\bibitem{robbins1970statistical}
H.~Robbins.
\newblock Statistical methods related to the law of the iterated logarithm.
\newblock {\em The Annals of Mathematical Statistics.}, 41(5):1397--1409, 1970.

\bibitem{robbins1970boundary}
H.~Robbins and D.~Siegmund.
\newblock Boundary crossing probabilities for the {W}iener process and sample
  sums.
\newblock {\em The Annals of Mathematical Statistics.}, pages 1410--1429, 1970.

\bibitem{robbins1973statistical}
H.~Robbins and D.~Siegmund.
\newblock Statistical tests of power one and the integral representation of
  solutions of certain partial differential equations.
\newblock {\em Bulletin of the Institute of Mathematics Academia Sinica.},
  1(3):93--120, 1973.

\bibitem{salminen2018exponential}
Paavo Salminen and Lyudmila Vostrikova.
\newblock On exponential functionals of processes with independent increments.
\newblock {\em Theory of Probability \& Its Applications.}, 63(2):267--291,
  2018.

\bibitem{sato1999levy}
K.~Sato.
\newblock {\em L{\'e}vy Processes and Infinitely Divisible Distributions}.
\newblock Cambridge studies in advanced mathematics. Cambridge University
  Press, 1999.

\bibitem{ville1939etude}
J.~Ville.
\newblock {\em Etude critique de la notion de collectif}.
\newblock Gauthier-Villars Paris, 1939.

\bibitem{wald1947sequential}
A.~Wald.
\newblock {\em Sequential Analysis}.
\newblock Wiley mathematical statistics series. J. Wiley \& sons, Incorporated,
  1947.

\bibitem{widder1944positive}
D.~V. Widder.
\newblock Positive temperatures on an infinite rod.
\newblock {\em Transactions of the American Mathematical Society}, 55:85--95,
  1944.

\end{thebibliography}
\end{document}